\documentclass[12pt]{amsart}
\usepackage{marginnote}
\usepackage[utf8]{inputenc}
\usepackage{setspace}
\usepackage[english]{babel}
\usepackage{mathabx}
\usepackage{framed}
\usepackage{soul}
\usepackage[all]{xy}
\usepackage[margin=1in]{geometry}
\usepackage{arydshln}
\usepackage[colorinlistoftodos]{todonotes}
\usepackage{pb-diagram}
\usepackage[mathscr]{euscript}
\usepackage{multicol}
\usepackage{stmaryrd}
\usepackage{empheq}
\usepackage{tikz-cd}
\tikzset{
  symbol/.style={
    draw=none,
    every to/.append style={
      edge node={node [sloped, allow upside down, auto=false]{$#1$}}}
  }
}

\numberwithin{equation}{section}

\usepackage{microtype}

\newcommand{\F}{\mathbb F}

\newcommand{\file}[1]{\path{#1}}

\usepackage{lmodern,booktabs}

\usepackage{amsmath,amsfonts,amssymb,amsthm,mathrsfs,latexsym,mathtools}
\usepackage{commath}
\usepackage[T1]{fontenc}
\usepackage[colorlinks=true, pdfstartview=FitV, linkcolor=blue,citecolor=blue,urlcolor=blue]{hyperref}
\usepackage{caption}
\usepackage{subcaption}

\DeclareMathAlphabet{\mathbbmsl}{U}{bbm}{m}{sl}

\usetikzlibrary{matrix}
\newcommand{\ol}[1]{\overline{#1}}

\newcommand{\sM}{\mathsf{M}}
\newcommand{\cD}{\mathcal{D}}
\newcommand{\fF}{\mathfrak{F}}

\newcommand{\tC}{\widetilde{C}}
\newcommand{\tW}{\widetilde{W}}
\newcommand{\tD}{\widetilde{D}}

\newcommand{\C}{\mathbb{C}}
\newcommand{\Z}{\mathbb{Z}}

\newcommand{\bbQ}{\mathbb{Q}}
\newcommand{\Hom}{\textup{Hom}}

\newcommand{\Aut}{\textup{Aut}}
\newcommand{\tr}{\textup{tr}}

\newcommand{\PP} {\mathbb{P}}

\newcommand{\FF}{\mathbb{F}}

\newcommand{\cC}{\mathcal{C}}

\newcommand{\cO}{\mathcal{O}}

\newcommand{\cM}{\mathcal{M}}

\newcommand{\cP}{\mathcal{P}}

\DeclareMathOperator{\End}{End}
\DeclareMathOperator{\Mor}{Mor}

\DeclareMathOperator{\rank}{rank}
\DeclareMathOperator{\ord}{ord}
\DeclareMathOperator{\Nm}{N}
\DeclareMathOperator{\dv}{div}

\newenvironment{red}
{\relax\color{red}}
{\hspace*{.5ex}\relax}

\newcommand{\ber}{\begin{red}}
\newcommand{\er}{\end{red}}

\newenvironment{blue}
{\relax\color{blue}}
{\hspace*{.5ex}\relax}

\newcommand{\beb}{\begin{blue}}
\newcommand{\eb}{\end{blue}}

\newcommand {\Q} {{\mathbb Q}}

\usepackage{amscd}

\usepackage{enumitem}
\usepackage{comment}

\newtheorem{theorem}{Theorem}[section]
\newtheorem{definition}[theorem]{Definition}
\newtheorem{proposition}[theorem]{Proposition}
\newtheorem{corollary}[theorem]{Corollary}
\newtheorem{question}[theorem]{Question}
\newtheorem{example}[theorem]{Example}
\newtheorem{lemma}[theorem]{Lemma}

\newtheorem{remark}[theorem]{Remark}

\newtheorem{notation}[theorem]{Notation}

\newtheorem{thm}{Theorem}

\tikzset{commutative diagrams/.cd,
mysymbol/.style={start anchor=center,end anchor=center,draw=none}
}

\title[An elliptic curve of Mordell--Weil rank 76]{An elliptic curve
over $\mathbb{C}(t)$ of Mordell--Weil rank 76}

\author[K.-H.\ Lee]{Kyu-Hwan Lee$^{\star}$}
\thanks{$^{\star}$K.-H.\ Lee was supported by NSF grant DMS-2617278.}
\address{Department of Mathematics, University of Connecticut, Storrs, CT 06269, U.S.A. \hfill \break \indent Korea Institute for Advanced      Study, Seoul 02455, Republic of Korea}
\email{khlee@math.uconn.edu}

\author{Yilong Zhang}
\address{Department of Mathematics,
University of Georgia,
Athens, GA 30602, U.S.A.}
\email{yilong.zhang@uga.edu}

\date{\today}

\begin{document}

\begin{abstract}
We construct a monic polynomial $f\in\Z[t]$ of degree $216$ such that the
Mordell--Weil group of the elliptic curve $y^2=x^3+f(t)$ over $\C(t)$ has rank 76. The largest previously known Mordell--Weil rank
of an elliptic curve over $\C(t)$ was $68$, attained by the curve
$y^2=x^3+t^{360}+1$ that Shioda constructed in 1992.
\end{abstract}

\maketitle
\tableofcontents
\section{Introduction}

In 1992, Shioda constructed the elliptic curve
\begin{equation}\label{eqn_Shi360}
    y^2=x^3+t^{360}+1
\end{equation}
of Mordell--Weil rank $68$ over $\C(t)$ \cite[p.~110]{Shioda1992}.
For more than three decades, this was the largest known rank over
$\C(t)$. In this paper, we construct an elliptic curve of rank $76$
over $\C(t)$. Both Shioda's curve and ours have constant
$j$-invariant zero. In Shioda's example, the configuration of
singular fibers is governed by multiplication by the $360$th
roots of unity. The key idea of our construction is to replace
this multiplicative symmetry by the translational symmetry
of an elliptic curve.

Let $B$ be a smooth projective complex curve and let $\pi\colon S\to B$
be an elliptic surface with a section and at least one singular fiber.
The generic fiber $E$ of $\pi$ is an elliptic curve over the function
field $\C(B)$. The group of sections of $\pi$ is naturally identified
with the Mordell--Weil group $E(\C(B))$, which is finitely generated.
Its rank is called the \emph{Mordell--Weil rank} of the elliptic surface.
In particular, when $B=\PP^1$, this group is $E(\C(t))$.
Our work is motivated by the following question of Sch\"utt and Shioda.

\begin{question}[\cite{SchShi}, Question~14.3]\label{Question_MW68}
Is there a uniform upper bound for the Mordell--Weil ranks of complex
elliptic surfaces over $\PP^1$?
\end{question}

Question~\ref{Question_MW68} remains open, as does its analogue
for elliptic curves over $\Q$ \cite{Elkies-survey,PPVW19}.
For a given surface, the Shioda--Tate formula relates the rank to
the Picard number and the configuration of reducible fibers.
Since the classes of a fiber and the zero section are independent,
one obtains the general bound
\[ \rank E(\C(t))\leq \rank\operatorname{NS}(S)-2 \leq h^{1,1}(S)-2. \]
Since $h^{1,1}(S)$ can be arbitrarily large as $S$ varies,
this inequality alone does not yield a uniform upper bound
for the Mordell--Weil rank. Moreover, even for a given surface,
the bound can be far from sharp. For instance, it gives $598$
for Shioda's surface~\eqref{eqn_Shi360}, whose actual rank is $68$.

Shioda obtained the exact rank of \eqref{eqn_Shi360} by computing
the Picard number of the associated Delsarte surface and applying
the Shioda--Tate formula \cite{Shi86,Shioda1992}
(see also \cite[\S13.2.2]{SchShi19}).
One might try to obtain larger ranks by varying the exponent $360$.
Heijne \cite{Heijne12} showed, however, that $68$ is the maximal
rank in the class of elliptic Delsarte surfaces he considered,
which includes the entire family $y^2=x^3+t^n+1$.

Our construction draws on a different approach due to
Libgober \cite{Lib12}. Observe that Shioda's surface is
\emph{isotrivial}, i.e., all its smooth fibers are isomorphic
to the elliptic curve $A\colon v^2=u^3+1$ of $j$-invariant zero.
For a nonconstant squarefree polynomial $f\in\C[t]$, let
$C\to\PP^1$ be the cyclic cover defined by $w^6=f(t)$.
Libgober \cite{Lib12} showed that the Mordell--Weil rank
of the elliptic curve $y^2=x^3+f(t)$ over $\C(t)$ is twice
the largest integer $k$ for which there is a
$\mu_6$-equivariant isogeny
\[ J(C)\sim A^k\times J', \]
where $J'$ is an abelian variety and $\mu_6$ acts on each
copy of $A$ by complex multiplication.

For $f(t)=t^{360}+1$, Libgober \cite[Example~4.5]{Lib12}
obtained $k=34$, thereby giving another proof of Shioda's
rank computation.
Guided by this interpretation, we seek a
configuration of branch points that exhibits a large group of symmetries. We find one with $k=38$.

\begin{theorem} \label{thm:main}
    There exists an elliptic surface $S\to \mathbb P^1$ with Weierstrass equation
    $$y^2=x^3+f_{216}(t),$$
    where $f_{216}(t)\in \Z[t]$ is a polynomial of degree 216, such that the Mordell--Weil rank of $S$ is 76, i.e., $$\operatorname{rank}\operatorname{MW}(S/\mathbb P^1)=76. $$
\end{theorem}
The polynomial $f_{216}(t)$ has $216$ distinct roots, which
are the $u$-coordinates of the $432$ points in a translate of
the subgroup $A[12\sqrt{-3}]$ of the Eisenstein elliptic curve
$A\colon v^2=u^3+1$. Its coefficients are listed in
Table~\ref{tab:coeff}. The associated elliptic surface
$S\to\PP^1$ has $216$ singular fibers, all of type~$\mathrm{II}$,
one over each root of $f_{216}(t)$. Its topological Euler
characteristic is $\chi_{top}(S)=432$ and its geometric genus is
$p_g(S)=35$.

\begin{remark}\normalfont
Although $f_{216}$ has integral coefficients,
the only point of $E$ over $\Q(t)$ is the origin.
On the other hand, all sections are defined over
$\overline{\Q}(t)$, and hence there exists a number field $L$
such that $E(L(t))=E(\C(t))$
(see the proof of Proposition~\ref{prop:reduction}).
We expect the smallest such field $L$ to have large degree
over $\Q$. For the analogous question concerning Shioda's
surface, see \cite{ButlerElsenhans26}.
\end{remark}

\begin{remark}\normalfont
Over rational function fields of positive characteristic, ranks
are unbounded both in the isotrivial case \cite{TS67} and in the
non-isotrivial case \cite{Ulmer}. Over $\C$, the smooth
Mordell--Weil groups of Farb and Looijenga \cite{FL25}, defined
using $C^\infty$ sections up to isotopy, also have unbounded rank.
\end{remark}

Our construction also yields an elliptic surface of rank $68$
outside the class of Delsarte surfaces. Interestingly, it is
a quadratic twist of the surface in Theorem~\ref{thm:main}.

\begin{theorem}\label{thm:twist}
    The elliptic surface $$y^2=x^3+(t^3+1)^3f_{216}(t)$$
    has Mordell--Weil rank $68$.
\end{theorem}

\noindent\textbf{Outline of the proof of Theorem~\ref{thm:main}.}
In Shioda's example, the roots of $t^{360}+1$ form a single orbit
under multiplication by the $360$th roots of unity. In our case,
the analogous symmetry becomes apparent when we pass to the
double cover $u\colon A\to\PP^1$. The $216$ roots of $f_{216}$
lift to a single orbit of $432$ points under translation by
$A[12\sqrt{-3}]$. Since $u$ identifies $R$ with $-R$, only translations by
the four points of $A[2]$ descend to automorphisms of $\PP^1$.
To exploit the full symmetry, we therefore work with
the pullback $\widetilde S\to A$.

Let $\widetilde C\to A$ be the cyclic cover of degree six
obtained by adjoining a sixth root of $f_{216}(u)$. It is
branched at these $432$ points. By Libgober's description
\cite{Lib12}, sections of $\widetilde S\to A$ correspond to
$\mu_6$-equivariant maps $\widetilde C\to A$. We use Hodge
theory to detect such maps in the cohomology of $\widetilde C$.

The factorization $[12\sqrt{-3}]=[6]\circ[2\sqrt{-3}]$ allows
us to pass to intermediate sextic covers of $A$, each branched
at only $36$ points. On each of these covers, the lifts of
translations by the $6$-torsion points of $A$ form a finite
Heisenberg group. Five of the covers admit an additional
symmetry coming from an automorphism of $A$ of order two or
three. It is the combination of these symmetries that allows
us to identify subspaces of cohomology giving rise to sections.
The five contributions remain independent upon pullback to
$\widetilde C$ because translations act on them by distinct
characters.

We thus obtain a subgroup of rank $144$ in the Mordell--Weil
group of $\widetilde S\to A$. Under the involution $R\mapsto -R$
on the base, its invariant and anti-invariant subgroups have
ranks $76$ and $68$, respectively. The invariant sections
descend to $S$, giving the lower bound of $76$. The
anti-invariant sections give sections of the quadratic twist
in Theorem~\ref{thm:twist}.

For the upper bound, we return to the cyclic cover
$C\colon w^6=f_{216}(t)$ of $\PP^1$. Reduction modulo a prime
of good reduction preserves the independence of equivariant
maps from $C$ to $A$. Since the reduced maps are defined over
a common finite field, some power of Frobenius fixes them all.
Using the Cartier operator on differentials, we show that
the single prime $73$ suffices to establish the matching
upper bound of $76$.\\

\noindent \textbf{Structure of the paper.} In Section \ref{sec:prelim}, we recall general facts about isotrivial elliptic surfaces and give a Hodge-theoretic characterization of Mordell--Weil rank. In Section \ref{sec_prepare}, we introduce the polynomial $f_{216}(t)$ and the corresponding isotrivial elliptic surface $S\to \mathbb P^1$. We base change with respect to a double cover $A\to \mathbb P^1$. In Section \ref{sec_lower_bound}, we show the lower bound of the rank is $76$ using representations of finite Heisenberg groups. In Section \ref{sec_upper_bound}, we show the upper bound of the rank is $76$ by reduction to positive characteristic. In Section \ref{sec_properties}, we recover $f_{216}(t)$ by a recursive formula and obtain the elliptic surface $S\to \mathbb P^1$ by a sequence of base changes of a rational elliptic surface.\\

\noindent {\bf Acknowledgments}.\ This material is based upon work supported by the National Science Foundation under Grant No. DMS-2424556 while the authors were in residence at the Institute for Computational and Experimental Research in Mathematics in Providence, RI, during the {\em Computations on K3 Surfaces and Related Varieties} program. The second author would like to thank the organizers of the workshop {\em Doing Mathematics with AI Agents} on Nov 21, 2026 at Harvard. We would like to thank Cecília Salgado for helpful discussions. \\

\noindent {\bf Use of AI}.\ During the preparation of this paper, the authors used OpenAI's GPT-6.2 Astra and Anthropic's Claude Fable 5.2 to assist in exploring mathematical ideas and developing arguments.
The authors wrote the
manuscript, occasionally adapting wording suggested by AI.

\section{Mordell--Weil group of isotrivial elliptic surfaces} \label{sec:prelim}
In this section, we review the basic Hodge theory of isotrivial elliptic surfaces and the representation theory of cyclic covers of curves. We follow the discussions in \cite{Schoen88} and \cite{Lib12}.

Throughout this section, we will focus on an isotrivial elliptic surface $\pi:S\to B$ whose general fiber is the $j$-invariant $0$ elliptic curve. This is the unique complex elliptic curve with an automorphism of order 6. We first review some basic facts of this curve.

\subsection{Eisenstein elliptic curve}
Let $A$ be the Eisenstein elliptic curve $v^2=u^3+1$,
with the point $O$ at infinity. We fix the notation
\[
  \zeta=e^{2\pi i/6},\qquad \omega=\zeta^2,\qquad
  \mathcal O_K=\Z[\omega], \qquad
  K=\Q(\omega)=\bbQ(\zeta).
\]

We identify $\mathcal O_K$ with $\End(A)$ via $[\omega](u,v)=(\omega u,v)$. Since $\zeta=-\omega^2$, we have
\begin{equation}\label{eq:zeta}
  [\zeta](u,v)=(\zeta^{-2}u,\zeta^{-3}v),\qquad [\zeta]^*\eta=\zeta\eta,
\end{equation}
where $\eta=du/v\in H^{1,0}(A)$.

\subsection{The sextic cover}\label{sub:C}

Let $B$ be a smooth projective curve of genus $g$ and let $\pi:S\to B$ be an isotrivial elliptic surface with a section whose general fiber has $j$-invariant $0$.  This means all smooth fibers of $\pi$ are isomorphic to the Eisenstein elliptic curve $A$. We recall from \cite{Lib12} how to trivialize the family by a cyclic cover of $B$.

A minimal Weierstrass equation for $S$ has the form $$y^2=x^3+s,\qquad s\in H^0(B,\mathcal L^{\otimes 6}),$$
where $\mathcal L$ is the fundamental line bundle and $x$ and $y$ take values in $\mathcal L^{\otimes 2}$ and $\mathcal L^{\otimes 3}$ respectively (cf. \cite{Miranda}). We write
$$D=\textup{div}(s)=\sum_{i=1}^r m_i(P_i),\qquad d=\deg(\mathcal L)=\frac16\sum_{i=1}^rm_i,$$
where the points $P_i$ are distinct, and $1\le m_i\le 5$. The five multiplicities correspond to the Kodaira fibers of type II, IV, I$_0^*$, IV$^*$, II$^*$, respectively \cite{Kodaira63}.

Let $X$ be the normalization of the cyclic cover $w^6=s$ and let $\delta$ be the deck transformation of the covering map $X\to B$ given by $\delta\cdot w=\zeta w$. We assume $X$ is connected, as is automatic if $s$ has a simple zero. Note that after passing to a 6-fold cover $X\to B$, we can reparameterize the surface using $u=x/w^2$, $v=y/w^3$, and the family becomes the constant family  $v^2=u^3+1$. By \eqref{eq:zeta}, the deck transformation $\delta$ acts on $(u,v)$ by $[\zeta]$. Thus $S$ is birational to the quotient of $X\times A$ by the diagonal action of $\mu_6$.
We have the following commutative diagram

\begin{figure}[ht!]
\begin{tikzcd}[column sep=huge, row sep=large]
X\times A
  \arrow[r,dashed,"/\mu_6"]
  \arrow[d,"\operatorname{pr}_X"']
&
S \arrow[d,"\pi"]
\\
X \arrow[r,"/\mu_6"]
&
B.
\end{tikzcd}
\caption{Sextic base change of isotrivial elliptic surface}
\label{diagram_base_change}
\end{figure}
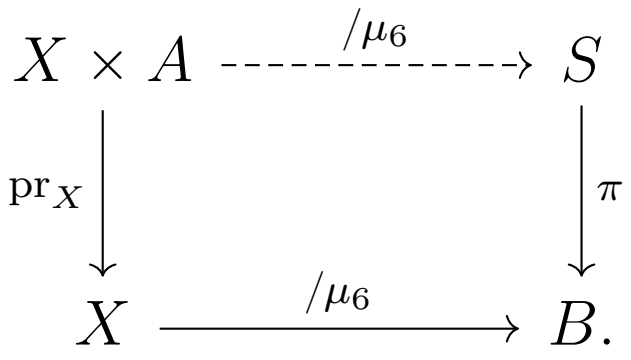

Let $\Mor_{\mu_6}(X,A)$ be the set of $\mu_6$-equivariant maps $X\to A$, i.e., the morphisms $\varphi: X\to A$ satisfying $\varphi\circ \delta=[\zeta]\circ\varphi$. The ring $\mathcal O_K$ acts on these maps by postcomposition. On $E$ the corresponding action of $[\omega]$ is $(x,y)\mapsto (\omega x,y)$.

The following is the description of the Mordell--Weil group used by Libgober for $B=\mathbb P^1$ \cite[Theorem 1.1 and (9)]{Lib12}. The same argument applies over an arbitrary base curve.

\begin{proposition}[\cite{Lib12}]\label{prop:sections}
There are natural isomorphisms of $\mathcal O_K$-modules
\[
   E(\C(B))\ \xrightarrow{\ \sim\ }\ \Mor_{\mu_6}(X,A)\ \xrightarrow{\ \sim\ }\Hom_{\mu_6}(J(X),A),
\]
 where $\delta$ acts on the Jacobian by pushforward of divisors.
 In particular,
\begin{equation}\label{eq:2r}
  \rank_\Z E(\C(B))=2\rank_{\mathcal O_K}E(\C(B)).
\end{equation}
\end{proposition}
\begin{proof}
Over $X$ a section gives an equivariant rational map to $A$, which extends to a morphism since $X$ is smooth and $A$ is proper. Conversely, any such morphism descends to a section. The second identification uses the universal property of the Abel--Jacobi map \cite[11.4.1]{BirLan04-complexAV}.
\end{proof}
In Libgober's formulation, the rank is twice the largest $k$ for which there is a $\mu_6$-equivariant isogeny $J(X)\sim A^k\times J'$, with $[\zeta]$ acting on each copy of $A$. For the maximal $k$, the remaining factor $J'$ has no nonzero equivariant homomorphism to $A$, and each copy of $A$ contributes $\End(A)\otimes \bbQ=K$.

Note that an analogue of Proposition \ref{prop:sections} was also considered by Tate and Shafarevich \cite{TS67} for isotrivial elliptic curves over $\mathbb F_p(t)$, and by Rubin and Silverberg \cite{RS01} over $\bbQ(t)$.

\begin{example}\normalfont
    For Shioda's surface \eqref{eqn_Shi360}, the curve $X$ is the compactification of $w^6=t^{360}+1$. This is a quotient of the Fermat curve of degree $360$.  Libgober \cite[Example 4.5]{Lib12} obtained $34$ equivariant factors isogenous to $A$, hence the rank is $68$.
\end{example}

In this paper, we work with $\C$, and we are particularly interested in the case when $B$ is $\mathbb P^1$ or a curve of genus one.

\subsection{The primitive subspace}
The deck transformation $\delta\in \Aut(X/B)$ induces an action by $\delta^*$ on the vector space $H^1(X,\bbQ)$, which admits primary decomposition
\begin{equation}\label{eqn_prim-decomp}
   H^1(X,\bbQ)\cong \bigoplus_{n|6}\ker \Phi_n(\delta^*),
\end{equation}
where $\Phi_n$ is the $n$-th cyclotomic polynomial. For example, the summand for $n=1$ is the invariant subspace $H^1(X,\bbQ)^{\delta^*}$. We call
$W(X):=H^1(X,\bbQ)_{\Phi_6}=\ker \Phi_6(\delta^*)$
the \textit{primitive subspace}. Since  $\Phi_6(T)=T^2-T+1$ has roots $\zeta$ and $\bar{\zeta}$, we have
$$W(X)\otimes \C\cong H^{1}(X,\C)_{\zeta}\oplus H^{1}(X,\C)_{\bar{\zeta}}.$$
Equivalently, $W(X)$ is the maximal $\bbQ$-subspace of $H^1(X,\bbQ)$ whose complexification decomposes into a direct sum of eigenspaces with respect to primitive characters.

The primitive subspace $W(X)$ is naturally a vector space over
$\Q[T]/(\Phi_6(T))\cong K$, where $T$ acts by
$\delta^*$. Under this identification, $\zeta$ acts
by $\delta^*$. Thus a rational subspace of $W(X)$
is $\mu_6$-stable if and only if it is a $K$-subspace. For every such subspace $N$, we have
\begin{equation}
    N\otimes_{\bbQ}\C=N_{\zeta}\oplus N_{\bar{\zeta}},\qquad N_{\bar{\zeta}}=\overline{N_{\zeta}},\qquad \dim_{\C}N_{\zeta}=\dim_KN,
\end{equation}
where $N_\zeta$ and $N_{\bar\zeta}$ are the $\zeta$ and $\bar{\zeta}$-eigenspaces
of $\delta^*$.

The decomposition \eqref{eqn_prim-decomp} also preserves the Hodge structures. Recall that $H^1(X,\C)=H^{1,0}(X)\oplus H^{0,1}(X)$, where $H^{1,0}(X)=H^0(X,\Omega_X)$ consists of holomorphic one-forms, and $H^{0,1}=\overline{H^{1,0}}$.

\begin{lemma}\label{lemma_dim_count}
    Let $g=g(B)$ and let $r$ be the number of distinct zeros of $s$. Then
\begin{enumerate}
    \item $\dim_KW(X)=2g-2+r$, and
    \item

    The $\zeta$-eigenspaces in $H^{1,0}(X)$ and $H^{0,1}(X)$ have dimensions
$$\big(h^{1,0}_{\zeta},h^{0,1}_{\zeta}\big)=(g-1+r-d,g-1+d).$$
\end{enumerate}
    In particular, if $D=\textup{div}(s)$ is reduced, then $r=6d$ and the two Hodge numbers are $g-1+5d$ and $g-1+d$.
\end{lemma}
\begin{proof}
    Let $B^{\circ}=B\setminus\{P_1,\ldots,P_r\}$.
   By \cite[Lemma 1.5]{Schoen88}, $\dim_KW(X)=-\chi_{top}(B^{\circ})=2g(B)-2+r$. So the first part follows. For the second part, according to \cite[Lemma 1.6b]{Schoen88}, for $j=1,5$, one computes the eigen-Hodge numbers as follows:
    $$\dim H^{1,0}(X)_{\zeta^j}=g-1+\frac16\sum_{i=1}^r\langle-jm_i\rangle_6,$$
    where $\langle n\rangle_6$ denotes the least nonnegative residue modulo six. For $j=1$ the residues are $6-m_i$, and for $j=5$ they are $m_i$. The formulas follow from $\sum_i m_i=6d$ and $h^{0,1}_{\zeta}=h^{1,0}_{\bar{\zeta}}$.
\end{proof}

 Let $\mathcal T(S)$ be the trivial lattice, i.e., the subgroup of $NS(S)$ generated by the zero section, a fiber, and the components of reducible fibers. Then by the base change diagram in Figure~\ref{diagram_base_change}, there is an isomorphism of rational Hodge structures
 \begin{equation}\label{eqn_HS-equivariant}
        H^2(S,\bbQ)/\mathcal T(S)_{\mathbb Q}\cong \big (W(X)\otimes_{\bbQ}H^1(A,\bbQ)\big)^{\mu_6}.
    \end{equation}

\begin{corollary}\label{cor_(2,0)_and_(1,1)}
    The (1,1)-part of the quotient in \eqref{eqn_HS-equivariant} is
    \begin{equation}\label{eqn_(1,1)}
        \big ( H^{1,0}(X)_{\zeta}\otimes H^{0,1}(A)_{\bar{\zeta}}\big )\oplus \big ( H^{0,1}(X)_{\bar{\zeta}}\otimes H^{1,0}(A)_{\zeta} \big ).
    \end{equation}
If $D$ is reduced, then $p_g(S)=h^{2,0}(S)=g-1+d$ and $h^{1,1}(S)=10d+2g$.
\end{corollary}
\begin{proof}
By \eqref{eq:zeta}, $H^{1,0}(A)=\C\eta$ has eigenvalue $\zeta$. Pairing with inverse characters gives \eqref{eqn_(1,1)} and
$$H^{2,0}(S)\cong H^{1,0}(X)_{\bar{\zeta}}\otimes H^{1,0}(A)_{\zeta}.$$
Using the fact that $H^{1,0}(X)_{\bar{\zeta}}=\overline{H^{0,1}(X)_{\zeta}}$, we have $h^{2,0}(S)=\dim H^{0,1}(X)_{\zeta}=g-1+d$ by Lemma \ref{lemma_dim_count} (2). For the second part, if $D$ is reduced, every singular fiber has type II and is irreducible. Hence by Shioda--Tate formula, and Lemma \ref{lemma_dim_count} (2) again, $h^{1,1}(S)=2(g-1+5d)+2=10d+2g$.
\end{proof}
Note that the Hodge numbers formulas for $h^{2,0}$ and $h^{1,1}$ hold for any nonconstant relatively minimal elliptic surfaces \cite[Lemma 4.1.1]{Miranda}.

We apply Lemma \ref{lemma_dim_count} and Corollary \ref{cor_(2,0)_and_(1,1)} to an interesting case below.
\begin{example}\normalfont\label{example_216}
    Let $B=\mathbb P^1$ and let $s=f(t)$ be a polynomial of degree $216$ with distinct roots. Then $d=36$ and by Lemma \ref{lemma_dim_count},
    $$\dim_{K}W(X)=214,\qquad (h^{1,0}_{\zeta},h^{0,1}_{\zeta})=(179,35).$$
    In fact, a basis of $H^{1,0}(X)_{\zeta}$ is given by the holomorphic differentials $t^idt/w^5$ for $0\le i\le 178$.  By Corollary \ref{cor_(2,0)_and_(1,1)}, we have $p_g(S)=35$, $h^{1,1}(S)=360$.

   For a base curve of genus one and a reduced divisor of degree $432$, we get $d=72$ and $$\dim_{K}W(X)=432,\qquad (h^{1,0}_{\zeta},h^{0,1}_{\zeta})=(360,72).$$
\end{example}

\subsection{A Hodge-theoretic criterion}\label{sec_Hodge_criterion}
We now give a Hodge-theoretic reformulation of
Libgober's description of the Mordell--Weil group (cf. Proposition \ref{prop:sections}) using the Shioda--Tate sequence and the Lefschetz (1,1) theorem. This will be particularly
useful for the representation-theoretic argument in
Section~\ref{sec_lower_bound}.

\begin{definition}\normalfont
We say that a $K$-subspace $N\subset W(X)$ is \emph{of holomorphic
type} if $N_\zeta\subset H^{1,0}(X)$.
We write
\[
  W^\flat=\{x\in W(X):x_\zeta\in H^{1,0}(X)\},
\]
where $x_{\zeta}$ denotes the projection of $x$ to the $\zeta$-eigenspace.
\end{definition}
The map $x\mapsto x_\zeta$ is $K$-linear.
Hence $x$ lies in a $K$-subspace of holomorphic type
if and only if $x_\zeta\in H^{1,0}(X)$, and the elements
with this property form the largest $K$-subspace of
holomorphic type in $W(X)$.

\begin{proposition}[Hodge-theoretic criterion]\label{prop:hodge}
Let $W^\flat$ be the largest $\mu_6$-stable rational subspace of $W(X)$ whose $\zeta$-eigenspace lies in $H^{1,0}(X)_{\zeta}$. Then
\[
  \rank_\Z E(\C(B))=\dim_\Q W^\flat=2\dim_K W^\flat.
\]
\end{proposition}
\begin{proof}
   Recall $\mathcal T(S)$ is the trivial lattice. Then there is the Shioda--Tate sequence \cite[Theorem 6.3]{SchShi},
$$0\to \mathcal T(S)\to NS(S)\to E(\C(B))\to 0.$$

Hence by the Lefschetz (1,1) theorem, $E(\C(B))_{\bbQ}$ is the space of (1,1)-classes in the right-hand side of \eqref{eqn_HS-equivariant}. To identify these classes in \eqref{eqn_HS-equivariant}, fix a nonzero $a\in H^1(A,\bbQ)$ and average $x\otimes a$ under the diagonal action. This gives a $\bbQ$-linear map
$$\Psi_a: W(X)\to \big (W(X)\otimes_{\bbQ}H^1(A,\bbQ)\big)^{\mu_6},$$
$$x\mapsto \frac16\sum_{j=0}^5(\delta^*)^jx\otimes ([\zeta]^*)^ja. $$

Note that the complexification of the right-hand side of \eqref{eqn_HS-equivariant} is $$\big (W(X)_{\C}\otimes H^1(A,\C)\big )^{\mu_6}=\big (W_{\zeta}\otimes H^{0,1}(A)_{\bar{\zeta}}\big )\oplus\big ( W_{\bar{\zeta}}\otimes H^{1,0}(A)_{\zeta}\big ).$$
Hence over $\C$ the formula becomes
$$\Psi_a(x)=x_{\zeta}\otimes a_{\bar{\zeta}}+x_{\bar{\zeta}}\otimes a_{\zeta}.$$

Both components of $a$ are nonzero, since they are conjugate. They span the two eigenlines of $H^1(A,\C)$, so $\Psi_a$ is an isomorphism of $\bbQ$-vector spaces. (In fact, $\Psi_a$ also preserves $K$-actions.) For rational $x$ the two displayed terms are conjugate. By \eqref{eqn_(1,1)}, $\Psi_a(x)$ has type (1,1) if and only if $x_{\zeta}\in H^{1,0}(X)_{\zeta}$. This proves the rank formula.
\end{proof}

\begin{remark}[Functoriality]\normalfont
    If $\pi'\colon X'\to X$ is a
nonconstant morphism of smooth projective curves commuting with
the indicated automorphisms of order six, pullback gives a
$K$-linear embedding of Hodge structures
\begin{equation}\label{eq:emb}
  (\pi')^*\colon W(X)\hookrightarrow W(X').
\end{equation}
It preserves and reflects holomorphic type, since the trace composed
with pullback is multiplication by $\deg\pi'$. For a quotient by a
finite group commuting with the sextic action, the image is the
invariant subspace, by averaging. The same holds for $W(X)^\flat$.
\end{remark}

\section{Preparations for the proof}\label{sec_prepare}

In this section, we construct the isotrivial elliptic surface $S\to \mathbb P^1$ defined by a specific polynomial $f(t) =f_{216}(t)$ of degree $216$. We introduce an auxiliary isotrivial elliptic surface $\widetilde{S}\to A$ fibered over a curve of genus one, with irregularity $q(\widetilde{S})=1$, as a quadratic base change of $S\to \mathbb P^1$.

\subsection{The Latt\`es map}
Recall that $A: v^2=u^3+1$ is the Eisenstein elliptic curve as before. The quotient map by $[-1]$ is the double cover $$u:A\to \mathbb P^1_u,\ (u,v)\mapsto u.$$
Then $\End(A)=\mathcal O_K=\Z[\omega]$, and every nonzero $\lambda\in \mathcal O_K$ defines an isogeny $[\lambda]:A\to A$ of degree $\mathrm N(\lambda)=\lambda\bar{\lambda}$. Moreover, since $[\lambda]$ commutes with $[-1]$, it induces a self-map $L_{\lambda}$ on $\mathbb P^1$ of the same degree. In other words, there is a commutative diagram

\begin{figure}[h!]
    \centering
\begin{tikzcd}[column sep=huge, row sep=large]
A
  \arrow[r,"{[\lambda]}"]
  \arrow[d,"u"]
&
A
  \arrow[d,"u"]
\\
\mathbb P^1 \arrow[r,"L_{\lambda}"]
&
\mathbb P^1.
\end{tikzcd}
    \caption{Latt\`es map}
    \label{fig:Lattes}
\end{figure}
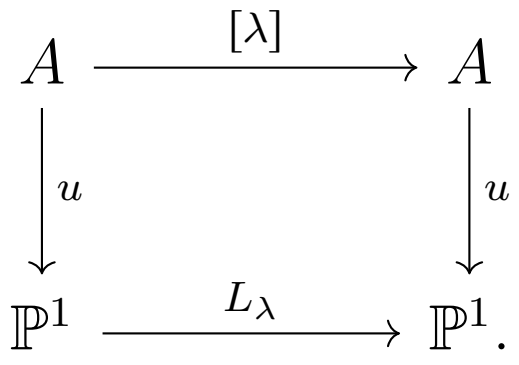
In particular, $L_{\lambda}=L_{-\lambda}$, and $L_{\lambda\mu}=L_{\lambda}\circ L_{\mu}$. We call $L_{\lambda}$ a \textit{Latt\`es map}. The map $L_2$ arising from multiplication by two on an
elliptic curve was studied by Latt\`es in 1918
\cite{Lattes1918}. For a modern account of Latt\`es maps,
their historical origins and their role in complex dynamics,
we refer to Milnor \cite{Milnor06}.

We denote $\beta=\sqrt{-3}=1+2\omega$. We are interested in two maps:
\begin{equation}\label{eqn_sqrt(-3)_on_x}
 L_2(u)=\frac{u(u^3-8)}{4(u^3+1)}, \qquad   L_{\beta}(u)=-\frac{u^3+4}{3u^2}.
\end{equation}

The first formula gives the $u$-coordinate of the multiplication-by-two map $[2]:A\to A$ (cf. \cite[III, Algorithms 2.3, (d)]{Sil86}). The second formula follows by taking the $u$-coordinate of $[\omega]R-[\omega^2]R$, see \cite[Lemma 3.16]{MPD26}. We note that $\deg(L_2)=4$ and $\deg(L_{\beta})=3$.

Lastly, we write $A[\lambda]=\ker(\lambda)$ and denote the translation by $a\in A$ by $\tau_a$.

\subsection{Definition of $f_{216}(t)$}
We consider the isogeny $$[12\beta]:A\to A$$ of degree $\mathrm{N}(12\beta)=12^2\cdot3=432$. Its fiber over a point $P$ is a coset of $A[12\beta]$, so translation by this group preserves the fiber. Only the translations by $A[2]$ descend through $u:A\to \mathbb P^1$.

\begin{proposition}
The image of $[12\beta]^{-1}(P)$ under $u$ consists of 216 points if $P\in A[2]\setminus \{O\}$ is a 2-torsion point, of $218$ points if $P=O$, and of $432$ points otherwise.

Equivalently, the Latt\`es map $$L_{12\beta}:\mathbb P^1\to \mathbb P^1$$
has degree $432$, and has four critical values $-1,-\omega,-\omega^2,\infty$. The fiber over $-1,-\omega,-\omega^2$ consists of $216$ simple ramification points. The fiber over $\infty$ consists of $214$ simple ramification points and $4$ unramified points.
\end{proposition}
\begin{proof}
Negation exchanges the fibers over $P$ and $-P$. If they are distinct, $u$ is injective on either one. Otherwise, the fiber is stable under negation. As $[12\beta]$ kills $A[2]$, the fiber over a nonzero point of order two has no fixed points and gives $216$ pairs. The fiber over $O$ has four fixed points and $214$ pairs. The claim regarding the Latt\`es map $L_{12\beta}$ follows from the commutativity of the diagram in Figure \ref{fig:Lattes}.
\end{proof}

We fix $T=(-1,0)\in A$, one of the nonzero 2-torsion points. We write $\tD\coloneqq[12\beta]^{-1}(T)\subset A$ for this set of 432 points on $A$, and $D=u(\tD)$ the 216 points on $\mathbb P^1$.    Equivalently, $D=L_{12\beta}^{-1}(-1)$ is the fiber of Latt\`es map $L_{12\beta}$ over the critical value $-1$. See Figure \ref{f_216 roots} for the distribution of the $216$ points on the sphere.

We view these sets as reduced divisors. Then $u^*D=\tD$ and $\infty\notin D$.

\begin{definition}\normalfont
    We define $f_{216}(t)$ to be the monic polynomial of degree $216$ with zero divisor $D$ on the affine $t$-line, so that
    $$f_{216}(t)=\prod_{R\in D}(t-R).$$

    We define $S\to \mathbb P^1$ to be the relatively minimal elliptic surface with Weierstrass equation \begin{equation}\label{eqn_Weierstrass}
       E: y^2=x^3+f_{216}(t).
    \end{equation}
\end{definition}

In Section \ref{sec_properties}, we show $f_{216}\in \Z[t]$.
\begin{remark}\normalfont
    If we choose $T$ to be another nonzero 2-torsion point, the corresponding set $D$ differs by a rotation by $\omega$ or $\omega^2$ on $\mathbb P^1$, and the resulting elliptic surfaces are isomorphic.
\end{remark}
\begin{proposition} \label{prop:free}
    The group $E(\C(t))$ is torsion-free and finitely generated.
\end{proposition}
\begin{proof}
All singular fibers of $S$ have type II. The torsion subgroup of $E(\C(t))$ embeds into the smooth locus of each fiber, and for a fiber of type II this is the additive group $\mathbb G_a$, which is torsion-free. Hence $E(\C(t))$ is torsion-free. It is finitely generated due to the Mordell--Weil theorem and the fact that $S/\mathbb P^1$ has a singular fiber.
\end{proof}

\subsection{Quadratic base change}\label{sec_quadratic_base_change}
We pull back the elliptic surface \eqref{eqn_Weierstrass} to the genus one base $A$ via the branched double cover $u:A\to \mathbb P^1$.
Let $\widetilde{S}\to A$ denote the relatively minimal regular model. Then we have the base change Cartesian diagram in the front face of the following commutative diagram

\begin{figure}[h!]
    \centering
\begin{tikzcd}[column sep={5.2em,between origins},
               row sep={3em,between origins}]
 & \tC\times A
     \arrow[rr,"2"] \arrow[dd,"{\operatorname{pr}_1}"{pos=.74}] \arrow[dl,dashed,"6"']
 &[4.5em] & C\times A
     \arrow[dd,"{\operatorname{pr}_1}"{pos=.74}] \arrow[dl,dashed,"6"] \\
 \widetilde S \arrow[rr,crossing over,"2"] \arrow[dd,"\widetilde\pi"']
 & & S & \\[1.1em]
 & \tC \arrow[rr,"q"'] \arrow[dl,"{\operatorname{pr}_A}"',"6"]
 & & C \arrow[dl,"t","6"'] \\
 A \arrow[rr,"u"'] & & \PP^1
     \arrow[from=2-3,crossing over,"\pi"] &
\end{tikzcd}
\caption{Quadratic base change of $S\to \mathbb P^1$ and the sextic cover}
    \label{fig:placeholder}
\end{figure}
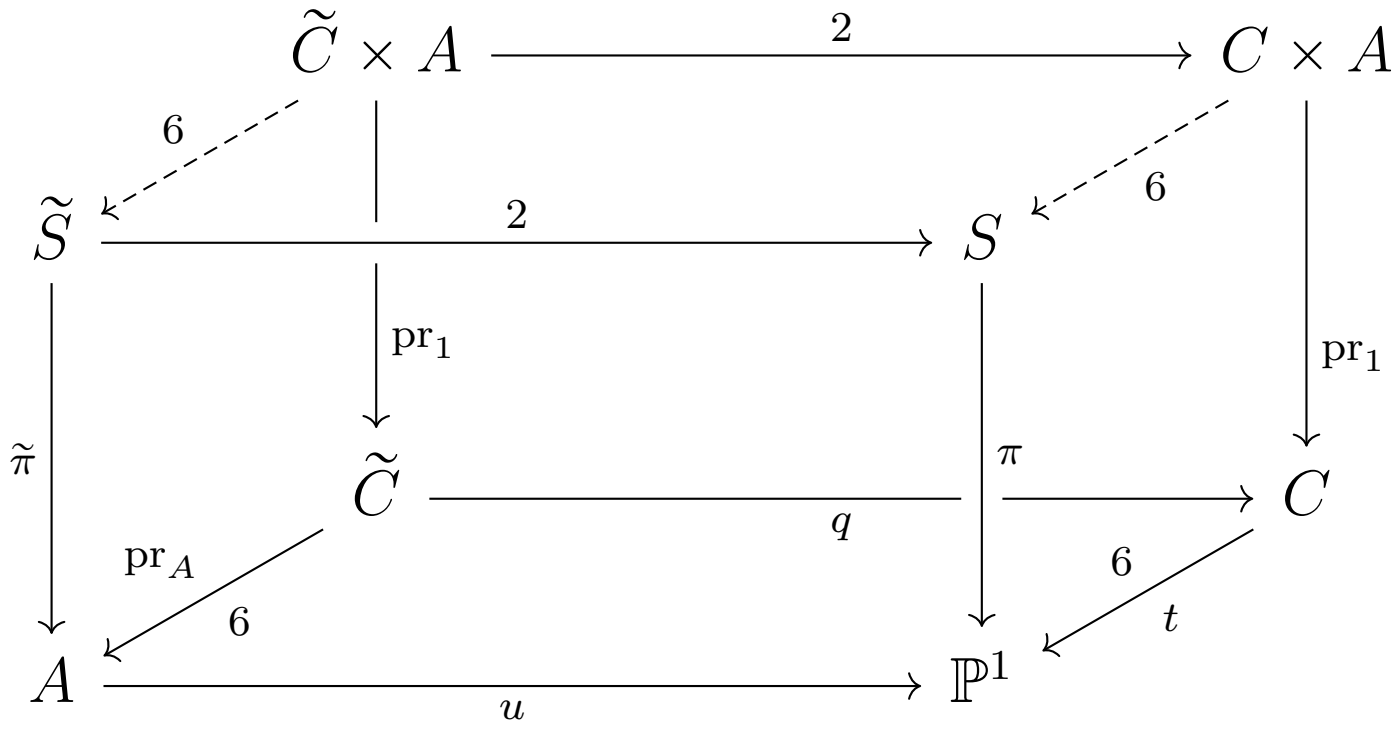

The numbers on the arrows show the degrees. The vertical maps are elliptic fibrations. The horizontal arrows are branched double covers. The diagonal
arrows are cyclic covers of degree six. The curves $C$ and $\widetilde{C}$ are the associated sextic covers such that the base changes $C\times_{\mathbb P^1} S$ and  $\widetilde{C}\times_A \widetilde{S}$ are birational to $C\times A$ and $\widetilde{C}\times A$, respectively (cf. Figure \ref{diagram_base_change}). Note that the four branch points of $u:A\to\mathbb P^1$ lie outside $D$. Hence the fiber product $S\times_{\mathbb P^1}A$ is smooth and equals $\widetilde{S}$, and $\widetilde S\to S$ is a double cover branched along four smooth fibers.

The curves $C$ and $\widetilde{C}$ have affine equations:
$$C:w^6=f_{216}(t),\qquad \widetilde{C}:w^6=f_{216}(u),\ v^2=u^3+1.$$
We note that the deck transformation $\delta$ acts by $w\mapsto \zeta w$ on both curves. The elliptic involution $\iota:v\mapsto -v$ on $\widetilde{C}$ commutes with $\delta$ and induces the quotient map $q:\widetilde{C}\to C$.

We use the notation
\[
    W=W(C),\qquad \tW=W(\tC).
\]
By Example \ref{example_216}, $\dim_K W=214$ and
$\dim_K\tW=432$. Proposition~\ref{prop:hodge} identifies $\tW^{\flat}$
with $E(\C(A))\otimes_\Z\Q$ once $a\in H^1(A,\Q)$ is chosen.
We use the same $a$ for both surfaces. The integral group of
sections is a $\Z[\omega]$-module. Only after tensoring with
$\Q$ do we regard it as a $K$-vector space.

\begin{proposition}
    The elliptic surface $\widetilde{S}\to A$ has $432$ singular fibers of type \textup{II}. It has Weierstrass equation
    $$y^2=x^3+f_{216}(u),\ v^2=u^3+1.$$
\end{proposition}

\subsection{Descent of sections}\label{sub:descent}

The involution of $A$ acts on sections of $\widetilde S$ by
Galois conjugation over $\C(t)$. Under Proposition~\ref{prop:sections}
this sends $\varphi\colon\tC\to A$ to $\varphi\circ\iota$.
In particular it acts on the source alone, even though the target
is also $A$. The invariant sections are exactly those defined over
$\C(t)$. Hence
\begin{equation}\label{eq:rank}
  \operatorname{MW}(S/\PP^1)=E(\C(t))
      =E(\C(A))^\iota=\operatorname{MW}(\widetilde S/A)^\iota .
\end{equation}

Write $\tW^\flat_\pm=\ker(\iota^*\mp1\mid \tW^\flat)$. The identification of
Proposition~\ref{prop:hodge} intertwines conjugation on sections
with $\iota^*$, since $\iota^*$ commutes with $\delta^*$ and acts
only on the first factor in the averaging formula. By \eqref{eq:emb},
$q^*W=\tW^\iota$ and $q^*W^\flat=\tW^\flat_+$. Thus
Proposition~\ref{prop:hodge} gives
\begin{equation}\label{eq:two-ranks}
  \rank_\Z E(\C(A))=2\dim_K \tW^\flat,\qquad
  \rank_\Z E(\C(t))=2\dim_K \tW^\flat_+ .
\end{equation}

The other eigenspace has an equally concrete interpretation. Put
$h(t)=t^3+1$ and let $E^{(h)}$ be the quadratic twist \cite[Section 5.4]{SchShi19}
\[
  E^{(h)}\colon\quad y^2=x^3+h(t)^3 f(t).
\]

The pair of two curves $E$ and $E^{(h)}$ are isomorphic after passing to a quadratic double cover:
Over $\C(A)=\C(t)(v)$, where $v^2=h(t)$, the isomorphism
$E^{(h)}\to E$ sends $(x,y)$ to $(x/v^2,y/v^3)$. Conjugating
$v$ to $-v$ negates this map. It therefore identifies
$E^{(h)}(\C(t))$ with the anti-invariant subgroup of $E(\C(A))$.
After tensoring with $\Q$ the two eigenspaces give a direct sum,
and $\rank_\Z E^{(h)}(\C(t))=2\dim_K \tW^\flat_-$.

The two rank assertions in the introduction therefore reduce to
a single calculation on $\tC$.

\begin{theorem}\label{thm:upstairs}
The elliptic surface $\widetilde S\to A$ has Mordell--Weil rank $144$.
The invariant and anti-invariant subgroups have ranks $76$ and
$68$, respectively. Equivalently,
\begin{equation}\label{eq:rank-goal}
     \dim_K \tW^\flat=72,\qquad \dim_K \tW^\flat_+=38,\qquad \dim_K \tW^\flat_-=34 .
\end{equation}
\end{theorem}

In particular, this implies Theorems~\ref{thm:main} and \ref{thm:twist}.

In Section~\ref{sec_lower_bound} we construct an $\iota^*$-stable
$K$-subspace $N\subset \tW^\flat$ from five intermediate covers. Three
contribute $12$ dimensions each, and the other two, exchanged by
$\iota$, contribute $18$ each. The calculation in
Proposition~\ref{prop:lower} gives
\[
   \dim_K N=3\cdot12+2\cdot18=72,\qquad
   \dim_K N^\iota=8+6+6+18=38 .
\]
In particular, this gives the lower bound
\begin{equation}\label{eq:N-iota}
  \rank_\Z E(\C(t))\ \ge\ 2\dim_K N^\iota .
\end{equation}
The upper bound in Section~\ref{sec_upper_bound} gives $N^\iota=\tW^\flat_+$. To prove that $N=\tW^\flat$, we use the action of the Heisenberg groups on the intermediate covers to rule out any further anti-invariant classes.

\section{Lower bound}\label{sec_lower_bound}
In this section, we prove $\rank E(\C(t)) \ge 76$. By the discussion above (cf. \eqref{eq:N-iota}), it suffices to construct a $K$-subspace $N\subset\tW$ of  holomorphic type with $\iota^*N=N$ and $\dim_KN^\iota=38$.

The construction is based on the factorization $[12\beta]=[6]\circ[2\beta]$ of the isogeny that defines the branch divisor $\tD$. We show that the sextic cover $\tC\to A$ is the pullback, under the isogeny $[2\beta]$, of twelve sextic covers $Y_Q\to A$ branched along only $36$ points, and that the primitive space $\tW$ decomposes accordingly into twelve pieces (Proposition \ref{prop:decomp}). Each curve $Y_Q$ carries the action of a finite Heisenberg group. For five of the twelve curves $Y_Q$ there is an additional automorphism, which allows us to split off a subspace of holomorphic type.
\subsection{The intermediate covers $Y_Q\to A$}\label{sub:intermediate}
Recall that the sextic cover $\tC\to A$ is branched along $\tD=[12\beta]^{-1}(T)$.
The isogeny $[12\beta]$ factors as
\begin{equation}\label{eqn_isogeny_factor}
    A\xrightarrow{\ [2\beta]\ } A\xrightarrow{\ [6]\ } A,
\end{equation}

which induces the factorization $L_{12\beta}=L_6\circ L_{2\beta}$ of the  Latt\`es map. We call the second copy of $A$ in \eqref{eqn_isogeny_factor} the \textit{middle curve}. We note
$$A[2\beta]=A[2]\oplus A[\beta]$$
is the kernel of the first isogeny, and is a group of order $\mathrm N(2\beta)=12$. We also note $A[2\beta]\subset A[6]$ since $6=-\beta\cdot 2\beta$. Besides the origin, $A[2\beta]$ consists of

\begin{itemize}
    \item the three points $T, [\omega]T,[\omega^2]T$ of order two,
    \item the two points $Q_{\pm}=(0,\pm1)$ of order three, and
    \item six points of order six.
\end{itemize}

The $432$ points of $\tD$ form $36$ cosets of $A[2\beta]$, and $[2\beta]$ maps them onto the $36$ points of $[6]^{-1}(T)$ on the middle curve. We are thus led to consider the sextic covers of the middle curve branched along $36$ points.

For each $Q\in A[2\beta]$, the preimage $B_Q:=[6]^{-1}(Q)$ consists of $36$ points and is a translate of
$A[6]$, so the sum of its points is $6Q=O$. By Abel's theorem there
is a rational function $F_Q\in\C(A)$ such that
\begin{equation}\label{eq:FQ}
  \dv(F_Q)=B_Q-36(O).
\end{equation}
Note that when $Q=O$, $B_O=A[6]$, and $F_O$ has simple zeros at $A[6]\setminus \{O\}$ and a pole of order 35 at $O$.
Let $\varpi_Q\colon Y_Q\to A$ be the cyclic sextic cover defined by
$\theta^6=F_Q$, with the deck transformation $\delta_Q:\theta\mapsto \zeta\theta$. In the notation of Section \ref{sec:prelim}, this is the sextic cover associated to the base curve $A$, the line bundle $\mathcal L=\mathcal O_A(6(O))$, and the section $s_Q$ of $\mathcal L^{\otimes6}$ given by $F_Q$, whose zero divisor is $B_Q$. In other words, $Y_Q$ is the sextic cover attached to the isotrivial elliptic surface
$$\mathcal X_Q\to A,\qquad y^2=x^3+F_Q,$$
which has $36$ singular fibers of type II. The cover $\varpi_Q$ is totally ramified at the $36$ points of $B_Q$ and
unramified elsewhere, so $g(Y_Q)=91$ by Riemann--Hurwitz.
\begin{notation}\normalfont
    We use the notation
$$W_Q=W(Y_Q),\qquad U_Q=H^{1,0}(Y_Q)_{\zeta},\qquad V_Q=H^{0,1}(Y_Q)_{\zeta}.$$
\end{notation}
Therefore, we have Hodge decomposition $(W_Q)_{\zeta}=U_Q\oplus V_Q$. By Lemma \ref{lemma_dim_count} with $g=1,d=6$, and $r=36$, we have
\begin{equation}\label{eqn_30_6}
    \dim_KW_Q=36,\qquad \dim_{\C}U_Q=30,\qquad \dim_{\C}V_Q=6.
\end{equation}

To compare $Y_Q$ with $\tC$, we choose a point $S_Q\in A$ with $6S_Q=T-Q$, taking $S_T=O$ and we define
$$\alpha_Q:=\tau_{-S_Q}\circ[2\beta]:A\to A,\qquad \alpha_Q(R)=[2\beta]R-S_Q.$$
This is an unramified map of degree $12$ whose fibers are the cosets of $A[2\beta]$, and $\alpha_T=[2\beta]$. Since $6\alpha_Q(R)=[12\beta]R-T+Q$, we have
\begin{equation}\label{eqn_alpha_Q}
    \alpha_Q^{-1}(B_Q)=[12\beta]^{-1}(T)=\tD.
\end{equation}

\begin{lemma}\label{lem:bQ}
For every $Q\in A[2\beta]$, there is a morphism $\pi_Q\colon\tC\to Y_Q$ of degree $12$ compatible with the deck transformations, i.e., $\pi_Q\circ\delta=\delta_Q\circ \pi_Q$,
such that both squares in the following diagram are Cartesian.
\[
\begin{tikzcd}[column sep=large,row sep=large]
 Y_Q \arrow[d,"\varpi_Q"',"6"] &
 \tC \arrow[l,"\pi_Q"',"12"] \arrow[r,"q","2"']
     \arrow[d,"\operatorname{pr}_A"',"6"] &
 C \arrow[d,"t"',"6"] \\
 A & A \arrow[l,"\alpha_Q"',"12"] \arrow[r,"u","2"'] & \PP^1
\end{tikzcd}
\]
More precisely, writing $f=f_{216}$, we have $\pi_Q(R,w)=(\alpha_Q(R),w/b_Q(R))$
for some $b_Q\in\C(A)$ satisfying
\begin{equation}\label{eq:fa}
 b_Q^6=\frac{f\circ u}{F_Q\circ\alpha_Q},\qquad
 \dv(b_Q)=6\alpha_Q^*(O)-72(O).
\end{equation}
\end{lemma}

In other words, the single cover $\tC\to A$ is the pullback of each of the twelve sextic covers $Y_Q\to A$, and the elliptic surface $\widetilde{S}\to A$ is birational to the pullback of each of the twelve elliptic surfaces $\mathcal X_Q\to A$ under $\alpha_Q$.

\begin{proof} The right square is the base change in Section \ref{sec_quadratic_base_change}. For the left square, we compare the two functions $f\circ u$ and $F_Q\circ \alpha_Q$ on $A$. Since $u$ has a double pole at $O$ and $\alpha_Q$ is unramified, it follows from \eqref{eq:FQ} and \eqref{eqn_alpha_Q} that
$$\textup{div}(f\circ u)=\tD-432(O),\qquad \textup{div}(F_Q\circ \alpha_Q)=\tD-36\alpha_Q^*(O).$$

Hence the quotient of the two functions has divisor $6\big (6\alpha_Q^*(O)-72(O)\big )$. The divisor $\alpha_Q^*(O)$ is a coset $R_1+A[2\beta]$, where $[2\beta]R_1=S_Q$. As the points of $A[2\beta]$ sum to $O$ and $(2\beta)^2=-12$, the points of $6\alpha_Q^*(O)$ sum to
$$72R_1=-[2\beta]\big (6[2\beta]R_1\big )=-[2\beta](T-Q)=O.$$
By Abel's theorem, there is a function $b_Q$ with $\textup{div}(b_Q)=6\alpha_Q^*(O)-72(O)$, and after rescaling it satisfies \eqref{eq:fa}. Then $(w/b_Q)^6=F_Q\circ\alpha_Q$, so the formula for $\pi_Q$ defines a morphism over $\alpha_Q$ commuting with the sextic actions. Finally, $\C(\tC)=\C(A)(w)=\C(A)(w/b_Q)$, so $\tC$ is the pullback of $Y_Q$ under $\alpha_Q$, and $\deg\pi_Q=\deg\alpha_Q=12$.
\end{proof}

\begin{remark}\normalfont\label{rem:P1}
For $Q=T$ the left square is already visible on $\PP^1$. Let $f_{18}$ be the monic polynomial whose zero divisor is $u(B_T)=L_6^{-1}(-1)$. In the notation of \eqref{eq:recursion} we have $L_{2\beta}=A_1/B_1$ and
\[
    f_{216}(t)=B_1(t)^{18}\, f_{18}\bigl(A_1(t)/B_1(t)\bigr).
\]
Hence $(t,w)\mapsto (L_{2\beta}(t),w/B_1(t)^3)$ maps $C$ onto the curve $\theta^6=f_{18}(s)$, and $S$ is birational to the pullback of the elliptic surface $y^2=x^3+f_{18}(s)$ under the Latt\`es map $L_{2\beta}$. Similarly, the other three points of $A[2]$ correspond to quadratic twists of this surface. The covers $Y_Q$ with $Q\notin A[2]$ are not visible on $\PP^1$, since $\iota$ interchanges the covers attached to $Q$ and $-Q$ (Proposition~\ref{prop:decomp}). This is why we work on $A$: the isogeny $[2\beta]\colon A\to A$ is a Galois cover with group $A[2\beta]$, whereas among the translations by $A[2\beta]$ only those by $A[2]$ descend to $\PP^1$.
\end{remark}

We will use the following elementary observation several times.

\begin{lemma}\label{lem:leading}
Let $r\in\mu_6$ be a sixth root of unity and let $[r]$ be the corresponding
automorphism of $A$ (cf. \eqref{eq:zeta}). If a nonzero rational function $F$ on $A$ satisfies
$\dv(F\circ[r])=\dv(F)$, then
\begin{equation}\label{eq:leading}
  F\circ[r]=r^{\,n}F,\qquad n=\ord_O(F).
\end{equation}
\end{lemma}
\begin{proof}
We have $F\circ[r]=cF$ for some $c\in\C^\times$. The function $s=u/v$ is a local parameter at $O$, and $s\circ[r]=rs$ by \eqref{eq:zeta}. Writing $F=s^nh$ with $n=\ord_O(F)$ and $h$ a unit at $O$, and evaluating $(F\circ[r])/F=r^n(h\circ[r])/h$ at the fixed point $O$ gives $c=r^n$.
\end{proof}

Finally, we note that since $\pi_Q\circ\delta=\delta_Q\circ\pi_Q$, pullback gives a
$K$-linear embedding $\pi_Q^*\colon W_Q\hookrightarrow\tW$ which
preserves and reflects holomorphic type by~\eqref{eq:emb}.

\subsection{The Heisenberg group $H_Q$ and its representations}
Fix $Q\in A[2\beta]$. Translations by points of $A[6]$
preserve the branch locus $B_Q$ of $\varpi_Q$.
Let $H_Q$ be the group of all automorphisms
$h\in\Aut(Y_Q)$ satisfying
\[ \varpi_Q\circ h=\tau_a\circ\varpi_Q \quad\text{for some }a\in A[6]. \]
In this case, we say that $h$ \emph{covers} $\tau_a$. Since $\varpi_Q$ is surjective, such an $a$ is uniquely
determined by $h \in H_Q$.
\begin{lemma}\label{lem:heis}
The homomorphism $H_Q\to A[6]$ sending $h$ to $a$
when $h$ covers $\tau_a$ gives rise to an exact sequence
\begin{equation} \label{eq:pre} 1\longrightarrow\langle\delta_Q\rangle \longrightarrow H_Q\longrightarrow A[6]\longrightarrow 0. \end{equation}
In particular, every translation $\tau_a$ with $a\in A[6]$
is covered by exactly six elements of $H_Q$, and $|H_Q|=216$.
Moreover, the center of $H_Q$ is $\langle\delta_Q\rangle$.
\end{lemma}
\begin{proof}
This is a standard consequence of Mumford's theory of theta groups \cite[\S 1]{Mum66}, and we only sketch the argument. Recall that $Y_Q$ is the curve $\{\xi\in\mathcal L:\xi^{\otimes 6}=s_Q\}$ inside the total space of $\mathcal L=\mathcal O_A(6O)$.
The \emph{theta group} of $\mathcal L$
is defined by
\[
  \mathcal G(\mathcal L)
  =\{(a,\varphi):a\in A,\
    \varphi\colon\mathcal L\xrightarrow{\sim}
    \tau_a^*\mathcal L\}.
\]
Since $\tau_a^*\mathcal L\simeq\mathcal O_A(6(-a))$,
Abel's theorem implies that
$\tau_a^*\mathcal L\simeq\mathcal L$ if and only if
$a\in A[6]$.
Thus the projection $(a,\varphi)\mapsto a$
gives rise to the central extension
\[
  1\longrightarrow\C^\times
  \longrightarrow\mathcal G(\mathcal L)
  \longrightarrow A[6]\longrightarrow 0.
\]

An element $(a,\varphi)$ acts on the total space of $\mathcal L$ covering $\tau_a$. As $B_Q$ is invariant under translations by $A[6]$, it multiplies $s_Q$ by a constant, and exactly six rescalings of $\varphi$ fix $s_Q$. Thus the stabilizer of $s_Q$ in $\mathcal G(\mathcal L)$ is naturally identified with $H_Q$, with $\mu_6$ corresponding to $\langle \delta_Q\rangle$. Finally, the commutator pairing of $H_Q$ is the restriction of the commutator pairing of $\mathcal G(\mathcal L)$, which is non-degenerate on $A[6]$ by \cite[\S 1, Theorem 1]{Mum66}. Hence the center of $H_Q$ is $\langle\delta_Q\rangle$.
\end{proof}

For later use, we record the pairing that appeared in the proof. For $a,b\in A[6]$, choose lifts $\tilde a,\tilde b\in H_Q$
of $\tau_a,\tau_b$, respectively. Since $A[6]$ is abelian,
the commutator
\[
  e_Q(a,b)=\tilde a\,\tilde b\,\tilde a^{-1}\tilde b^{-1}
\]
lies in $\langle\delta_Q\rangle$. Moreover, it is independent
of the choice of the lifts, since $\langle\delta_Q\rangle$
is central in $H_Q$.
The resulting pairing
\begin{equation} \label{eq:eq}
  e_Q\colon A[6]\times A[6]\to\langle\delta_Q\rangle
\end{equation}
is bimultiplicative and alternating, and is nondegenerate by the proof of Lemma \ref{lem:heis}.

By Lemma~\ref{lem:heis}, the group $H_Q$ is a finite
Heisenberg group.
The following lemma follows from the finite
Stone--von Neumann theorem for Heisenberg groups
(cf.~\cite[\S 1, Proposition 3]{Mum66})
and character orthogonality.

\begin{lemma}\label{lem:reps}
Let $\xi\in\{\zeta,\zeta^{-1}\}$ be a primitive sixth
root of unity,
and let $\varrho\colon H_Q\to\operatorname{GL}(\mathsf R)$
be a finite-dimensional complex representation satisfying
$\varrho(\delta_Q)=\xi \operatorname{id}_{\mathsf R}$.
Then we have
\[ \tr\varrho(h)=0 \qquad \text{ for }\quad h\in H_Q\smallsetminus\langle\delta_Q\rangle.
\]
Moreover, up to isomorphism, there is a unique irreducible
representation $\mathsf V$ of $H_Q$
on which $\delta_Q$ acts as multiplication by $\xi$.
We have
\[ \dim \mathsf V =6, \qquad \mathsf R\simeq\mathsf V^{\oplus m}, \qquad m=\tfrac 1 6 \dim_\C\mathsf R. \]
\end{lemma}

We define
\[ \Aut_{\mu_6}(Y_Q)\coloneqq \{g\in\Aut(Y_Q):g\circ\delta_Q=\delta_Q\circ g\}. \]
For every $g\in\Aut_{\mu_6}(Y_Q)$, the induced map $g^*$
on $H^1(Y_Q,\Q)$ restricts to a $K$-linear automorphism
of $W_Q$. Since $g^*$ respects the Hodge decomposition, it preserves $W_Q^{\flat}$, and
its complexification preserves $U_Q$ and $V_Q$.
We define a representation
\[
  \varrho\colon\Aut_{\mu_6}(Y_Q)\to
  \operatorname{GL}_K(W_Q)
\quad \text{ by } \quad \varrho(g)=(g^{-1})^*. \]
We use the same notation for the restriction of the
complexified representation to $(W_Q)_\zeta$, on which
$\varrho(\delta_Q)$ acts as multiplication by $\zeta^{-1}$.
Since $H_Q\subseteq\Aut_{\mu_6}(Y_Q)$, we can regard
$U_Q$ and $V_Q$ as representations of $H_Q$.
By Lemma~\ref{lem:reps} with $\xi=\zeta^{-1}$,
all their irreducible constituents are isomorphic. Together with \eqref{eqn_30_6}, this gives the following

\begin{corollary}\label{cor_UQ}
    For every $Q\in A[2\beta]$, the representation $V_Q$ of $H_Q$ is irreducible, and $U_Q\cong V_Q^{\oplus 5}$. In particular, $\dim_KW_Q^{\flat}$ is a multiple of six.
\end{corollary}

Thus $H_Q$ alone cannot distinguish the holomorphic
part $U_Q$ from the antiholomorphic part $V_Q$. This motivates the introduction of a larger group containing $H_Q$.

\subsection{The action of $\Gamma_Q$ on $U_Q$ and $V_Q$} The group $\mu_6$ of automorphisms of $A$ acts on $A[2\beta]$. A point $Q\in A[2\beta]$ is fixed by $[-1]$ iff $Q\in A[2]$, and by $[\omega]$ iff $Q\in A[\beta]$, while the six points of order six have trivial stabilizer. For the construction of the enlarged group $\Gamma_Q$ and the subspace $\mathcal P_Q$ below, we restrict $Q$ to the five points of
\begin{equation}\label{eqn_nonzero}
   (A[2]\cup A[\beta])\smallsetminus\{O\}
  =\{T,\,[\omega]T,\,[\omega^2]T,\,Q_+,\,Q_-\}.
\end{equation}

Accordingly, we set
\begin{equation}\label{eq:re}
  (r,e)=(-1,2) \ \text{if } Q\in A[2]
  \quad \text{and} \quad
  (r,e)=(\omega,3) \ \text{if } Q\in A[\beta].
\end{equation}
Thus $r\in\mu_6$ has order $e$ and $[r]Q=Q$.
Consequently, $[r]$ preserves $B_Q$, and Lemma \ref{lem:leading} applied to  \eqref{eq:FQ} gives
\[
  F_Q\circ[r]=r^{-36}F_Q=F_Q.
\]
Thus  the automorphism $[r]$ of $A$
lifts to an automorphism $\gamma_Q$ of $Y_Q$ of order $e$,
given by
\[ \gamma_Q(R,\theta)=([r]R,\theta). \]
The automorphism $\gamma_Q$ commutes with $\delta_Q$
and normalizes $H_Q$.

\begin{definition}\normalfont
    We now define the desired enlargement of $H_Q$ to be
\[
  \Gamma_Q=\langle H_Q,\gamma_Q\rangle
  \subseteq \Aut_{\mu_6}(Y_Q).
\]
Then $\Gamma_Q/H_Q$ is cyclic of order $e$, generated
by the coset of $\gamma_Q$.
\end{definition}
\begin{remark}\normalfont
    The origin $Q=O$ is fixed by all of $\mu_6$, but the construction does not apply to it. Indeed, $\ord_O(F_O)=-35$, so that $F_O\circ[r]=rF_O$ by Lemma \ref{lem:leading}, and no lift of $[r]$ to $Y_O$ has order $e$. We will see in Remark \ref{rem:seven} that $Y_O$ and the six curves $Y_Q$ with $Q$ of order six do not contribute to the Mordell--Weil rank.
\end{remark}

\begin{lemma}\label{lem:traces}
The traces of $\gamma_Q^*$ on $U_Q$ and $V_Q$ are given by
\[ \bigl(\tr(\gamma_Q^*|_{U_Q}),\tr(\gamma_Q^*|_{V_Q})\bigr) = \begin{cases} (-2,-2) & \text{if } Q\in A[2],\\ (\omega-1,\omega^2-1) & \text{if } Q\in A[\beta]. \end{cases}
\]
\end{lemma}

\begin{proof}
We use the same notation $\eta$ for the pullback of $\eta=du/v$ to $Y_Q$.
The function $\theta$ has simple zeros at the $36$ ramification points of
$\varpi_Q$, where $\eta$ vanishes to order $5$, and poles of order $6$ at the
six points over $O$. Hence, for $\ell\in L(30(O))$, the form
$\ell\eta/\theta^5$ is holomorphic on $Y_Q$, and $\delta_Q^*$ multiplies it by
$\zeta^{-5}=\zeta$. Since $\dim L(30(O))=30=\dim_\C U_Q$ by \eqref{eqn_30_6}, and
similarly for $V_Q$, we obtain
\[
  U_Q=L(30(O))\,\eta/\theta^5,\qquad
  V_Q=\ol{L(6(O))\,\eta/\theta}.
\]
Since $[r]^*\eta=r\eta$ and $\gamma_Q^*\theta=\theta$, we have
\begin{equation} \label{eq:gQ}
  \gamma_Q^*(\ell\eta/\theta^j)=r\,(\ell\circ[r])\,\eta/\theta^j .
\end{equation}
The space $L(n(O))$ has the basis $u^i$, $u^iv$ of functions with pole orders
$0,2,3,\dots,n$ at $O$, and $\ell\mapsto\ell\circ[r]$ multiplies a basis
element of pole order $j$ by $r^{-j}$. As $r^6=1$ and $r\ne1$, for $6\mid n$
its trace is
\[
  \sum_{j=0}^{n}r^{-j}-r^{-1}=1-r^{-1}.
\]
By \eqref{eq:gQ}, the trace of $\gamma_Q^*$ on $U_Q$ is $r(1-r^{-1})=r-1$, and
on $V_Q$ it is the complex conjugate $r^{-1}-1$. For $r=-1$ and $r=\omega$
these are the stated values.
\end{proof}

\subsection{Subspaces of holomorphic type in $W_Q$}
\begin{proposition}\label{prop:pure}
Let $Q$ be a nonzero point of $A[2]\cup A[\beta]$ (cf. \eqref{eqn_nonzero}). There is a $K$-subspace    $\cP_Q\subset W_Q=H^1(Y_Q,\Q)_{\Phi_6}$ with the following properties.
\begin{enumerate}[label=\textup{(\roman*)}]
\item $\cP_Q$ is of holomorphic type: $(\cP_Q)_\zeta\subset U_Q\subset H^{1,0}(Y_Q)$. Equivalently, $\mathcal P_Q\subset W_Q^{\flat}$.
\item $\cP_Q$ is $\Gamma_Q$-stable, i.e., $g^*\cP_Q=\cP_Q$ for all $g\in\Gamma_Q$.
\item $\dim_K\cP_Q=12$ if $Q\in A[2]$, and $\dim_K\cP_Q=18$ if $Q\in A[\beta]$.
\item If $Q\in A[2]$, then $\tr\bigl(\gamma_Q^*|(\cP_Q)_\zeta\bigr)=4$.
\end{enumerate}
\end{proposition}

\begin{proof}
We consider the representation $\varrho$ of $\Gamma_Q$ on $(W_Q)_\zeta=U_Q\oplus V_Q$ and abbreviate $\mathsf V=V_Q$, $\mathsf U=U_Q$, $\mathsf H=H_Q$, $\Gamma=\Gamma_Q$, and $\gamma=\gamma_Q$. Recall that $(r,e)$ is defined in \eqref{eq:re}.

Let $\varepsilon\colon\Gamma\to\mu_e \subset \mathbb C^\times$ be the character that is trivial on $\mathsf H$
and satisfies $\varepsilon(\gamma)=r^{-1}$, and define
\[ \mathsf V^{(i)} \coloneqq \mathsf V\otimes\varepsilon^i \quad \text{ for }  i\in\Z/e. \] Thus
$\mathsf V^{(i)}$ is the space $\mathsf V$ on which $\mathsf H$ acts as before
while the operator $\gamma^*=\varrho(\gamma^{-1})$ is replaced by $r^i\gamma^*$. Since its restriction to $\mathsf H$ is
irreducible by Corollary \ref{cor_UQ}, each
$\mathsf V^{(i)}$ is irreducible.  By Lemma~\ref{lem:traces} the
number $\tr(\gamma^*|\mathsf V)$ is non-zero, so the traces
$r^i\tr(\gamma^*|\mathsf V)$ of $\varrho(\gamma^{-1})$ on the $\mathsf V^{(i)}$ are
pairwise distinct, and the representations $\mathsf V^{(i)}$, $i\in\Z/e$, are pairwise non-isomorphic.

Let $\mathsf R$ be a representation of $\Gamma$ whose restriction to $\mathsf H$ is
isomorphic to a sum of $m$ copies of $\mathsf V$. The space
$\Hom_{\mathsf H}(\mathsf V,\mathsf R)$ has dimension $m$ by Schur's
lemma, and $\Gamma$ acts on it by $g\cdot\Theta=g\circ\Theta\circ g^{-1}$ for $\Theta \in \Hom_{\mathsf H}(\mathsf V,\mathsf R)$.
The action of $\mathsf H$ is trivial on $ \Hom_{\mathsf H}(\mathsf V,\mathsf R)$. Thus the action factors through the cyclic group
$\Gamma/\mathsf H$, and $\Hom_{\mathsf H}(\mathsf V,\mathsf R)$ decomposes as
    a direct sum of characters $\varepsilon^i$. The evaluation map
\[
  \mathsf V\otimes_\C\Hom_{\mathsf H}(\mathsf V,\mathsf R)
  \longrightarrow\mathsf R,\qquad
  v\otimes\Theta\longmapsto\Theta(v),
\]
is an isomorphism of $\Gamma$-representations.
Therefore
\begin{equation} \label{eq:Rm}
  \mathsf R\simeq\bigoplus_{i\in\Z/e}\bigl(\mathsf V^{(i)}\bigr)^{\oplus m_i},
  \qquad\sum_i m_i=m .
\end{equation}

By Corollary \ref{cor_UQ} this applies to $\mathsf R=\mathsf U$ with
$m=5$. Taking the trace of $\gamma^*$ we find
\begin{equation}\label{eq:mult}
  \tr(\gamma^*|\mathsf U)=\Bigl(\sum_{i\in\Z/e}m_ir^i\Bigr)\tr(\gamma^*|\mathsf V),
  \qquad\sum_{i\in\Z/e}m_i=5 .
\end{equation}
If $r=-1$, Lemma~\ref{lem:traces} turns the first identity of \eqref{eq:mult} into
$-2 = (m_0-m_1)(-2)$. Thus $m_0-m_1=1$, and the second identity of
\eqref{eq:mult} gives $m_0+m_1=5$.
Hence $(m_0,m_1)=(3,2)$, and
\begin{equation} \label{eq:uv-1}  \mathsf U \cong \bigl(\mathsf V^{(0)}\bigr)^{\oplus 3} \oplus\bigl(\mathsf V^{(1)}\bigr)^{\oplus 2}.\end{equation}
Similarly, if $r=\omega$, we get \[
  m_0+m_1\omega+m_2\omega^2=\frac{\omega-1}{\omega^2-1}
   =\frac1{\omega+1}=-\omega=1+\omega^2 .
\]
Since $1+\omega+\omega^2=0$, we have $m_0-1=m_1=m_2-1$. With $m_0+m_1+m_2=5$, this gives $(m_0,m_1,m_2)=(2,1,2)$, and
\begin{equation} \label{eq:uv-2}  \mathsf U \cong \bigl(\mathsf V^{(0)}\bigr)^{\oplus 2} \oplus \mathsf V^{(1)} \oplus\bigl(\mathsf V^{(2)}\bigr)^{\oplus 2}.\end{equation}

Let $\chi_i$ be the character of $\mathsf V^{(i)}$.
We claim that the character $\chi_i$ takes values in $K$.
Since $\varepsilon$ is trivial on $\mathsf H$, the
restrictions of $\mathsf V^{(i)}$ to $\mathsf H$ are
all isomorphic to $\mathsf V|_{\mathsf H}$.
Moreover, since $\mathsf V$ is contained in the
$\zeta$-eigenspace of $\delta_Q^*$, we have
\[ \varrho(\delta_Q)=\zeta^{-1}\operatorname{id}_{\mathsf V}. \]
It follows from Lemma~\ref{lem:reps} that
\[ \chi_i(h)= \begin{cases} 6\zeta^{-j} & \text{if } h=\delta_Q^j,\\ 0 & \text{if } h\in\mathsf H\smallsetminus \langle\delta_Q\rangle. \end{cases}
\]
In particular, $\chi_i$ takes values in $K$ on $\mathsf H$.
Let $\sigma$ be an automorphism of $\C$ fixing $K$,
and let $\mathsf V^\sigma$ be the representation obtained
by applying $\sigma$ to the matrix entries of
$\mathsf V=\mathsf V^{(0)}$.
Its character is $\sigma\circ\chi_0$.
Since $\chi_0$ takes values in $K$ on $\mathsf H$,
we have
$\mathsf V^\sigma|_{\mathsf H}\simeq\mathsf V|_{\mathsf H}$.
It follows from \eqref{eq:Rm} with $m=1$ that
$\mathsf V^\sigma\simeq\mathsf V^{(i)}$ for some
$i\in\Z/e$.
Evaluating their characters at $\gamma^{-1}$, we obtain
\[ \sigma(\chi_0(\gamma^{-1})) =\chi_i(\gamma^{-1}) =r^i\chi_0(\gamma^{-1}). \]
By Lemma~\ref{lem:traces},
$\chi_0(\gamma^{-1})=\tr(\gamma^*|_{\mathsf V})$
is a nonzero element of $K$, so it is fixed by $\sigma$.
Thus $r^i=1$, and hence $i=0$.
It follows that $\sigma\circ\chi_0=\chi_0$ for every
automorphism $\sigma$ of $\C$ fixing $K$.
Therefore $\chi_0$ takes values in $K$, and so does
$\chi_i=\varepsilon^i\chi_0$ for any $i \in \Z/e$, since $\varepsilon$
takes values in $K$.

For $i\in\Z/e$, define the $K$-linear endomorphism of $W_Q$ by
\[ \mathsf p_i=\frac{6}{|\Gamma|}\sum_{g\in\Gamma}\chi_i(g^{-1})\,\varrho(g). \]
Under the identification $(W_Q)_\zeta\simeq W_Q\otimes_K\C$,
the action of $K$ on $W_Q$ extends to the usual scalar
multiplication by elements of $K\subset\C$ on $(W_Q)_\zeta$.
Thus, after extension of scalars from $K$ to $\C$,
$\mathsf p_i$ is the canonical projection of $(W_Q)_\zeta$
onto its $\mathsf V^{(i)}$-isotypic component
 \cite[\S 2.6]{Ser77}. Hence the $\mathsf p_i$ are pairwise orthogonal $\Gamma$-equivariant idempotents of $W_Q$.
Define
\[
   \cP_Q:=\bigoplus_{i\neq0}\mathsf p_i(W_Q).
\]
Then it is a $K$-subspace of $W_Q$, stable under $\Gamma$, such that $(\cP_Q)_\zeta$
is the sum of the $\mathsf V^{(i)}$-isotypic components of
$\mathsf U\oplus\mathsf V$ with $i\ne0$. Since
$\mathsf V=\mathsf V^{(0)}$ is irreducible and not isomorphic to
$\mathsf V^{(i)}$ for $i\ne0$, these components are contained in
$\mathsf U$. This proves (i) and (ii).

Removing the $\mathsf V^{(0)}$-isotypic component from
the decompositions in \eqref{eq:uv-1} and \eqref{eq:uv-2},
we obtain
\[ (\cP_Q)_\zeta\simeq \begin{cases} (\mathsf V^{(1)})^{\oplus2} & \text{if } r=-1,\\ \mathsf V^{(1)}\oplus(\mathsf V^{(2)})^{\oplus2} & \text{if } r=\omega. \end{cases} \]
Since each $\mathsf V^{(i)}$ has dimension six and
$\dim_K\cP_Q=\dim_\C(\cP_Q)_\zeta$, this proves (iii).

If $Q \in A[2]$, then $r=-1$ and
\[ \tr(\gamma^*|_{\mathsf V^{(1)}}) =\varepsilon(\gamma^{-1})\tr(\gamma^*|_{\mathsf V}) =r\, \tr(\gamma^*|_{\mathsf V})=(-1)\cdot(-2)=2 \] by Lemma~\ref{lem:traces}. Thus $\tr(\gamma^*|_{(\cP_Q)_\zeta})=2+2=4$, proving (iv).
\end{proof}

\subsection{The action of $A[2\beta]$ on $\tW$}
Having constructed the subspaces $\cP_Q$ of holomorphic
type in $W_Q$, we now consider their images under
$\pi_Q^*$ in $\tW$. To establish their linear independence,
we study the action of $A[2\beta]$ on $\tW$.

\begin{lemma}\label{lem:G}\hfill
\begin{enumerate}[label=\textup{(\alph*)}]
\item We have $ \iota^*(\pi_T^*\theta)=\pi_T^*\theta. $

\item For every $g\in A[2\beta]$, there is a unique automorphism
$\tilde g$ of $\tC$ lifting the translation $\tau_g$
of $A$ and satisfying $\pi_T\circ\tilde g=\pi_T$.
The map $A[2\beta]\to\Aut(\tC)$, $g\mapsto\tilde g$, is a group
homomorphism. Moreover, $\tilde g$ commutes with $\delta$,
and we have
\( \iota\circ\tilde g\circ\iota^{-1}=\widetilde{(-g)}. \)

\item For every $Q\in A[2\beta]$, there exists a character $\lambda_Q:A[2\beta]\to \mu_6\subset \C^{\times}$ satisfying
$$\tilde{g}^*(\pi_Q^*\theta)=\lambda_Q(g)\pi_Q^*\theta\quad \textup{for all}\ g\in A[2\beta].$$
\item For every $Q\in A[2\beta]$ we have $\lambda_{-Q}=\lambda_Q^{-1}$. Moreover, the twelve characters $\lambda_Q$, $Q\in A[2\beta]$, are pairwise distinct, so that every character $A[2\beta]\to \mu_6$ is of the form $\lambda_Q$.
\end{enumerate}
\end{lemma}
\begin{proof}
To simplify the notation, we write $\alpha=[2\beta]$
and $\theta_Q=\pi_Q^*\theta$ for each $Q\in A[2\beta]$.

\textup{(a)}
Since $S_T=O$, we have $\alpha_T=\alpha$ and
$\alpha_T^{-1}(O)=A[2\beta]$. By Lemma~\ref{lem:bQ}, we have
\[
  \dv(b_T)=\sum_{R\in A[2\beta]}6(R)-72(O)
  =\sum_{R\in A[2\beta]\smallsetminus\{O\}}6(R)-66(O).
\]
Thus $\dv(b_T)$ is invariant under $[-1]$ and
$\ord_O(b_T)=-66$.
Since $\iota$ lifts $[-1]$, we have
$\iota^*b_T=b_T\circ[-1]=b_T$ by \eqref{eq:leading}.
Moreover, $\iota^*w=w$ by definition. Hence
\[
  \iota^*\theta_T=\iota^*(w/b_T)=w/b_T=\theta_T.
\]

\textup{(b)}
Since $\theta_T=w/b_T$ and $\alpha_T=\alpha$, we have
\[
  \C(\tC)=\C(A)(\theta_T),\qquad
  \theta_T^6=F_T\circ\alpha.
\]
For $g\in A[2\beta]=\ker\alpha$, the assignments
\[
  \tilde g^*|_{\C(A)}=\tau_g^*,\qquad
  \tilde g^*\theta_T=\theta_T
\]
define the unique automorphism $\tilde g$ lifting
$\tau_g$ and satisfying $\pi_T\circ\tilde g=\pi_T$.
It is immediate that $g\mapsto\tilde g$ is a group
homomorphism and that $\tilde g$ commutes with $\delta$.

The automorphism $\iota\circ\tilde g\circ\iota^{-1}$
lifts $\tau_{-g}$, and by (a) its pullback fixes
$\theta_T$.
By the uniqueness of such lifts, we obtain
\[
  \iota\circ\tilde g\circ\iota^{-1}=\widetilde{(-g)}.
\]

\textup{(c)}
Since $\alpha_Q\circ\tau_g=\alpha_Q$ and
$\theta_Q^6=F_Q\circ\alpha_Q$, we have
\[ (\tilde g^*\theta_Q)^6 =\tilde g^*(\theta_Q^6) =F_Q\circ\alpha_Q\circ\tau_g =F_Q\circ\alpha_Q =\theta_Q^6. \]
Thus $\tilde g^*\theta_Q=\lambda_Q(g)\theta_Q$
for some $\lambda_Q(g)\in\mu_6$.
Since $g\mapsto\tilde g$ is a group homomorphism,
$\lambda_Q$ is a character of $A[2\beta]$.

\textup{(d)}
Put $c_Q=\theta_Q/\theta_T=b_T/b_Q\in\C(A)^\times$. Since $\tilde g^*\theta_T=\theta_T$ and $\tilde g^*\theta_Q=\lambda_Q(g)\theta_Q$, we have \[ c_Q\circ\tau_g=\tilde g^*c_Q =\lambda_Q(g)c_Q. \] On the other hand, since $\alpha_Q(R)=\alpha(R)-S_Q$, we have $\alpha_Q^{-1}(O)=\alpha^{-1}(S_Q)$. By Lemma~\ref{lem:bQ}, we obtain \[ \dv(c_Q)=\dv(b_T)-\dv(b_Q) =\alpha^*\bigl(6(O)-6(S_Q)\bigr). \] Putting $D_Q=6(O)-6(S_Q)$, we have $\dv(c_Q)=\alpha^*D_Q$.

We use the observation that if $c\in\C(A)^\times$
satisfies $\dv(c)=\alpha^*D$ for a divisor $D$ on $A$,
then $c$ is invariant under translations by $A[2\beta]$
if and only if $D$ is principal.
Indeed, since $\alpha^*\C(A)$ is the invariant subfield
of $\C(A)$ under these translations, if $c$ is invariant,
then $c=d\circ\alpha$ for some $d\in\C(A)^\times$.
Thus
\[
  \alpha^*D=\dv(c)=\alpha^*\dv(d).
\]
Since $\alpha^*$ is injective on divisors, we obtain
$D=\dv(d)$.
Conversely, if $D=\dv(d)$, then $c/(d\circ\alpha)$
has zero divisor and is therefore constant.
Hence $c$ is invariant under translations by $A[2\beta]$.

If $\lambda_Q=\lambda_{Q'}$, then $c_Q/c_{Q'}$
is invariant under translations by $A[2\beta]$.
Hence $D_Q-D_{Q'}=6(S_{Q'})-6(S_Q)$ is principal.
By Abel's theorem, we obtain
\[ 6S_{Q'}-6S_Q=Q-Q'=O. \]
Thus $Q=Q'$, proving the pairwise distinctness of the characters. Since $A[2\beta]\cong (\Z/2)^2\times \Z/3$ has exactly twelve characters with values in $\mu_6$, every such character is one of the $\lambda_Q$.

Finally, the divisor $D_{Q}+D_{-Q}$ is principal
by Abel's theorem, since
\[ -6S_{Q}-6S_{-Q}=Q+(-Q)-2T=O. \]
Hence $c_{Q}c_{-Q}$ is invariant under translations
by $A[2\beta]$, giving $\lambda_{Q}\lambda_{-Q}=1$.
\end{proof}
For a character $\lambda\colon A[2\beta]\to\mu_6\subset K^\times$, define
\[ \tW(\lambda) \coloneqq \{x\in\tW:\ \tilde g^*x=\lambda(g)\,x\ \text{ for all }g\in      A[2\beta]\}. \] The subspaces $\tW(\lambda)$ belonging to distinct characters are        linearly independent.
\begin{lemma}\label{lem:eigen}
The following hold.
\begin{enumerate}[label=\textup{(\alph*)}]
\item $\pi_Q^*(W_Q)\subset\tW(\lambda_Q)$ for every $Q\in A[2\beta]$.
\item $\iota^*\tW(\lambda)=\tW(\lambda^{-1})$ for every character
$\lambda$ of $A[2\beta]$.
\end{enumerate}
\end{lemma}

\begin{proof}
(a) Let $g\in A[2\beta]$ and choose $k$ with
$\zeta^k\lambda_Q(g)=1$.
Since $\alpha_Q\circ\tau_g=\alpha_Q$ and $\delta^*$
fixes $\C(A)$ pointwise, the pullback
$(\tilde g\circ\delta^k)^*$ on $\C(\tC)$ fixes
$\alpha_Q^*\C(A)$ pointwise.
It also fixes $\pi_Q^*\theta$ by the
choice of $k$ and by Lemma~\ref{lem:G}(c). Hence it induces the identity on
\[ \pi_Q^*\C(Y_Q) =\alpha_Q^*\C(A)(\pi_Q^*\theta), \]
and we obtain $\pi_Q\circ\tilde g\circ\delta^k=\pi_Q$.
Taking pullbacks on cohomology, we have
\[ (\delta^*)^k\tilde g^*\pi_Q^*=\pi_Q^*. \]
Thus for $x\in\pi_Q^*(W_Q)$, we obtain
$\tilde g^*x=\zeta^{-k}x=\lambda_Q(g)x$.

(b) By Lemma~\ref{lem:G}(b), we have
$\iota\circ\tilde g=\widetilde{(-g)}\circ\iota$.
Taking pullbacks, we obtain
$\tilde g^*\iota^*=\iota^*\,\widetilde{(-g)}^{\,*}$.
Since $\iota^*$ is $K$-linear, for any $x\in\tW(\lambda)$
we have
\[ \tilde g^*\iota^*x =\lambda(-g)\iota^*x =\lambda(g)^{-1}\iota^*x. \]
Thus $\iota^*\tW(\lambda)\subseteq\tW(\lambda^{-1})$,
and equality follows from the fact that $\iota^*$
is an involution.
\end{proof}

We now decompose $\tW$ and $\tW^\flat$ using the twelve characters $\lambda_Q$.

\begin{proposition}\label{prop:decomp}
\hfill
\begin{enumerate}[label=\textup{(\alph*)}]
\item For every $Q\in A[2\beta]$ we have $\pi_Q^*W_Q=\tW(\lambda_Q)$, and
\[
    \tW=\bigoplus_{Q\in A[2\beta]}\pi_Q^*W_Q .
\]
\item Put $\tW^\flat_Q\coloneqq\pi_Q^*(W_Q^\flat)$. Then $\tW^\flat_Q=\tW^\flat\cap\pi_Q^*W_Q$ and
\[
    \tW^\flat=\bigoplus_{Q\in A[2\beta]}\tW^\flat_Q .
\]
\item For every $Q\in A[2\beta]$ we have $\iota^*\pi_Q^*W_Q=\pi_{-Q}^*W_{-Q}$ and $\iota^*\tW^\flat_Q=\tW^\flat_{-Q}$.
\end{enumerate}
\end{proposition}

\begin{proof}
\textup{(a)} The automorphisms $\tilde g$ commute with $\delta$, so the operators $\tilde g^*$ are $K$-linear on $\tW$. They form a finite abelian group of exponent six, and $\mu_6\subset K$. Hence $\tW$ is the direct sum of the eigenspaces $\tW(\lambda)$, where $\lambda$ runs through the characters of $A[2\beta]$ with values in $\mu_6$. By Lemma~\ref{lem:G}(d), these are the twelve characters $\lambda_Q$. By Lemma~\ref{lem:eigen}(a) and \eqref{eqn_30_6}, each $\tW(\lambda_Q)$ contains the subspace $\pi_Q^*W_Q$ of dimension $36$. Since $12\cdot36=432=\dim_K\tW$ by Example~\ref{example_216}, we must have $\pi_Q^*W_Q=\tW(\lambda_Q)$ for every $Q$.

\textup{(b)} Each $\tilde g^*$ preserves $\tW^\flat$, so the
decomposition in (a) restricts to $\tW^\flat$. Since $\pi_Q^*$
preserves and reflects holomorphic type by~\eqref{eq:emb}, we have
$\tW^\flat\cap\pi_Q^*W_Q=\pi_Q^*(W_Q^\flat)$.

\textup{(c)} This follows from $\lambda_{-Q}=\lambda_Q^{-1}$,
Lemma~\ref{lem:eigen}(b) and $\iota^*\tW^\flat=\tW^\flat$.
\end{proof}

By Proposition~\ref{prop:hodge}, applied to $\widetilde S$ and to the surfaces $\mathcal X_Q$ of Section~\ref{sub:intermediate}, part (b) says that
\[
    \rank \operatorname{MW}(\widetilde S/A)=\sum_{Q\in A[2\beta]}\rank\operatorname{MW}(\mathcal X_Q/A),\qquad
    \rank \operatorname{MW}(\mathcal X_Q/A)=2\dim_K\tW^\flat_Q .
\]

\subsection{The involution $\iota$ and the lower bound}
\begin{lemma}\label{lem:iota}
For $Q\in A[2]$,  there is an involution $\bar\iota_Q$ of $Y_Q$ covering $\tau_{-2S_Q}\circ[-1]$ such that
$\pi_Q\circ\iota=\bar\iota_Q\circ\pi_Q$.
Moreover, if $Q\neq O$, then $\bar{\iota}_Q\in \Gamma_Q$ and
\[ \tr\bigl(\bar\iota_Q^{\,*}|_{(\cP_Q)_\zeta}\bigr) = \begin{cases} 4 & \text{if } Q=T,\\ 0 & \text{if } Q\ne T. \end{cases} \]
\end{lemma}

\begin{proof}
For $g\in A[2\beta]$, choose $k(g)\in\Z/6\Z$ with $\zeta^{k(g)}\lambda_Q(g)=1$. By the proof of Lemma~\ref{lem:eigen}(a), the twelve automorphisms $\tilde g\circ\delta^{k(g)}$ of $\tC$ form a group whose pullbacks fix $\pi_Q^*\C(Y_Q)$ pointwise. Since $\deg\pi_Q=12$, the field $\pi_Q^*\C(Y_Q)$ is the fixed field of this group. By Lemma~\ref{lem:G}(b), we have
\[
  \iota\circ\bigl(\tilde g\circ\delta^{k(g)}\bigr)\circ\iota^{-1}=\widetilde{(-g)}\circ\delta^{k(g)},
\]
and $k(-g)=k(g)$, because $\lambda_Q^2=\lambda_Q\lambda_{-Q}=1$ by Lemma~\ref{lem:G}(d) and $Q=-Q$. Thus $\iota$ normalizes this group, so $\iota^*$ preserves $\pi_Q^*\C(Y_Q)$ and induces an automorphism $\bar\iota_Q$ of $Y_Q$ with $\pi_Q\circ\iota=\bar\iota_Q\circ\pi_Q$. It is an involution commuting with $\delta_Q$, since $\iota$ is an involution commuting with $\delta$ and $\pi_Q$ is surjective.

Put $a=-2S_Q$ and $\nu_Q=\tau_a\circ[-1]$. Since $6S_Q=T-Q$ and $Q\in A[2]$, we have $a\in A[6]$ and $3a=Q-T$. By the definition of $\alpha_Q$, we have
\begin{equation} \label{eq:circ}
     \alpha_Q\circ[-1]=\nu_Q\circ\alpha_Q,
\end{equation}
so $\bar\iota_Q$ covers $\nu_Q$. This proves the first assertion, including $Q=O$.

Now suppose that $Q\neq O$. As $\gamma_Q$ covers $[-1]$, the automorphism $\bar\iota_Q\gamma_Q^{-1}$ covers $\tau_a$, and therefore
\begin{equation} \label{eq:bi} \bar\iota_Q=\tilde a\gamma_Q \quad \text{ for some } \tilde a\in H_Q. \end{equation}
In particular, $\bar\iota_Q\in\Gamma_Q$.

If $Q=T$, then $a=O$, so both $\bar\iota_T$ and $\gamma_T$ cover $[-1]$. Moreover, $\pi_T^*(\bar\iota_T^*\theta)=\iota^*(\pi_T^*\theta)=\pi_T^*\theta$ by Lemma~\ref{lem:G}(a), and hence $\bar\iota_T^*\theta=\theta=\gamma_T^*\theta$. We conclude that $\bar\iota_T=\gamma_T$, and Proposition~\ref{prop:pure}(iv) gives the trace $4$.

Suppose now that $Q\ne T$. Since $3a=Q-T\ne O$ and the pairing $e_Q$ in \eqref{eq:eq} is non-degenerate, there exists $c\in A[6]$ with $e_Q(c,3a)\ne1$. Put $b=3c\in A[2]$, so that $e_Q(b,a)=e_Q(c,3a)\ne1$, and choose a lift $\tilde b\in H_Q$ of $\tau_b$. Since $[-1]b=b$, the automorphisms $\tilde b\gamma_Q\tilde b^{-1}$ and $\gamma_Q$ both cover $[-1]$, and hence
\begin{equation} \label{eq:tg} \tilde b\gamma_Q\tilde b^{-1}=\delta_Q^k\gamma_Q \end{equation}
for some $k\in\Z/6\Z$. We take traces of both sides under $\varrho$ on $V_Q$, where $\varrho(\delta_Q)=\zeta^{-1}$ and $\tr\varrho(\gamma_Q)=\tr(\gamma_Q^*|_{V_Q})=-2\ne0$ by Lemma~\ref{lem:traces}. This gives $\zeta^{-k}=1$, so $\tilde b$ commutes with $\gamma_Q$. By \eqref{eq:bi} and the definition of $e_Q$, we obtain
\[ \tilde b\,\bar\iota_Q\,\tilde b^{-1} =\tilde b\tilde a\tilde b^{-1}\gamma_Q =e_Q(b,a)\,\bar\iota_Q.
\]
Since $e_Q(b,a)\ne1$ and $\langle\delta_Q\rangle$ acts faithfully by scalars under $\varrho$ on $(\cP_Q)_\zeta$, taking traces gives $\tr\bigl(\varrho(\bar\iota_Q)|_{(\cP_Q)_\zeta}\bigr)=0$. As $\bar\iota_Q$ is an involution, we have $\varrho(\bar\iota_Q)=\bar\iota_Q^{\,*}$. This completes the proof.
\end{proof}

We can now construct the subspace $N$. For the five points $Q\in \big (A[2]\cup A[\beta]\big )\setminus\{O\}$, let $\mathcal P_Q\subset W_Q^{\flat}$ be the subspace of Proposition \ref{prop:pure}, and we put
$$N_Q \coloneqq \pi_Q^*(\cP_Q)\subset\tW,\ \textup{for}\ Q\in\{T,[\omega]T,[\omega^2]T,Q_+\},$$
and $N_{Q_-}:=\iota^*N_{Q_+}$. Then $N_Q\subset \tW^\flat_Q$ in each case, by Proposition \ref{prop:decomp}.

\begin{proposition}\label{prop:lower}
The sum
$$N=N_T\oplus N_{[\omega]T}\oplus N_{[\omega^2]T}\oplus N_{Q_+}\oplus N_{Q_-}\subset \tW^{\flat}$$
is direct and stable under $\iota^*$, with
$$\dim_KN=3\cdot 12+2\cdot 18=72,\qquad \dim_KN^{\iota}=8+6+6+18=38.$$
In particular, we have $$\rank E(\C(t))\ge 76.$$
\end{proposition}

\begin{proof}
The sum is direct by Proposition~\ref{prop:decomp}, and $\dim_KN=3\cdot12+2\cdot18=72$ by Proposition~\ref{prop:pure}(iii). It remains to compute the $\iota^*$-invariants.

For $Q\in\{T,[\omega]T,[\omega^2]T\}$, Lemma~\ref{lem:iota} and Proposition~\ref{prop:pure}(ii) give
\[
  \iota^*N_Q=\iota^*\pi_Q^*\cP_Q=\pi_Q^*\,\bar\iota_Q^{\,*}\cP_Q=\pi_Q^*\cP_Q
  =N_Q ,
\]
and $\pi_Q^*$ identifies the $\iota^*$-invariants of $N_Q$ with the invariants of the involution $\bar\iota_Q^{\,*}$ on $\cP_Q$. The trace of a $K$-linear operator on $\cP_Q$ equals the trace of its complexification on $(\cP_Q)_\zeta$. Hence, by Lemma~\ref{lem:iota},
\[ \dim_K N_Q^{\iota} = \frac12\Bigl(12+\tr\bigl(\bar\iota_Q^{\,*}|_{(\cP_Q)_\zeta}\bigr)\Bigr)= \begin{cases} 8 & \text{if } Q=T,\\ 6 & \text{if } Q=[\omega]T \text{ or } [\omega^2]T. \end{cases} \]
Finally, $\iota^*$ interchanges $N_{Q_+}$ and $N_{Q_-}$, and the invariants of $N_{Q_+}\oplus N_{Q_-}$ are the elements $x+\iota^*x$ with $x\in N_{Q_+}$. They form a space of dimension $\dim_KN_{Q_+}=18$. Altogether $\dim_KN^\iota=8+6+6+18=38$, and \eqref{eq:N-iota} gives $\rank E(\C(t))\ge76$.
\end{proof}
\begin{remark}\label{rem:seven}\normalfont
We have used only five of the twelve points of $A[2\beta]$. The remaining seven points, namely $O$ and the six points of order six, do not contribute: once the upper bound of Section~\ref{sec_upper_bound} is known, we have $\tW^\flat_Q=0$ for these $Q$, that is, the elliptic surfaces $\mathcal X_Q\to A$ have Mordell--Weil rank zero. Moreover, $\tW^\flat_Q=N_Q$ for the five points above, so that $\tW^{\flat}=N$. This is shown in the proof of Theorems~\ref{thm:upstairs} and~\ref{thm:twist} at the end of Section~\ref{sec_upper_bound}. The following table records the resulting contributions of the twelve covers. Its last three columns give the total contribution of each row to the Mordell--Weil ranks of $\widetilde S\to A$, of $S\to\PP^1$ and of the quadratic twist $E^{(h)}$, respectively.
\begin{center}
\renewcommand{\arraystretch}{1.15}
\begin{tabular}{lcccccc}
\toprule
$Q$ & Number & $\dim_K\tW^\flat_Q$ & $\rank\operatorname{MW}(\mathcal X_Q/A)$ & $\widetilde S/A$ & $S/\PP^1$ & $E^{(h)}$\\
\midrule
$O$ & $1$ & $0$ & $0$ & $0$ & $0$ & $0$\\
$T$ & $1$ & $12$ & $24$ & $24$ & $16$ & $8$\\
$[\omega]T,\ [\omega^2]T$ & $2$ & $12$ & $24$ & $48$ & $24$ & $24$\\
$Q_+,\ Q_-$ & $2$ & $18$ & $36$ & $72$ & $36$ & $36$\\
$\ord(Q)=6$ & $6$ & $0$ & $0$ & $0$ & $0$ & $0$\\
\midrule
Total & $12$ & & & $144$ & $76$ & $68$\\
\bottomrule
\end{tabular}
\end{center}
\end{remark}

\section{Upper bound}\label{sec_upper_bound}

In this section, we establish the upper bound $\rank E(\C(t)) \le 76$, completing the proof of the main theorem.

\subsection{Reduction modulo $p$}

We retain the notation $f=f_{216}$.
Throughout this section, $p$ denotes a prime satisfying
\begin{equation}\label{eq:pcond}
   p\equiv1\pmod 6\qquad\text{and}\qquad
   f\bmod p\ \text{is squarefree in }\FF_p[t].
\end{equation}
We fix an algebraic closure $k=\overline{\FF}_p$ of $\FF_p$.
As we shall see, the choice $p=73$ suffices to establish
the desired upper bound. Since $f$ is monic, its
reduction $\bar f\in\FF_p[t]$ still has degree $216$.
Let $C_p$ be the smooth projective model of the affine
curve $w^6=\bar f(t)$ over $\FF_p$, and let $A_p$ be
the elliptic curve $v^2=u^3+1$ over $\FF_p$.
Fix a ring homomorphism
\[
  \Z[\omega]=\Z[\zeta]\longrightarrow\FF_p,\qquad
  \lambda\longmapsto\bar\lambda,
\]
and let $\mathfrak q$ denote its kernel.
Then $\bar\zeta$ is a primitive sixth root of unity in $\FF_p$ and $\bar\omega=\bar\zeta^2$. (These reductions should not be confused with the complex conjugates of \(\zeta\) and \(\omega\).)
Define automorphisms of $C_p$ and $A_p$, respectively, by
\[ \delta(t,w)=(t,\bar\zeta w),\qquad [\omega](u,v)=(\bar\omega u,v). \]
The assignment $\omega\mapsto[\omega]$ extends uniquely
to a ring homomorphism
\[ \Z[\omega]\longrightarrow\End(A_p),\qquad \lambda\longmapsto[\lambda]. \]

Let \( C_{p,k}\coloneqq C_p\times_{\FF_p}k \) and $ A_{p,k}\coloneqq A_p\times_{\FF_p}k$  be the base changes of $C_p$ and $A_p$ to $k$, respectively. We use the same notation for the
automorphisms induced by $\delta$ and $[\zeta]$
after base change. Put
\[ \cM_p\coloneqq \{\varphi\in\Mor_{k}(C_{p,k},A_{p,k}): \varphi\circ\delta=[\zeta]\circ\varphi\}. \]
Since $[\zeta]$ fixes only $O$, every $\varphi\in\cM_p$ maps each fixed point of $\delta$ to $O$.
Taking any such point as a base point, we obtain
an embedding
\[ \cM_p\hookrightarrow\Hom_{k}(J(C_{p,k}),A_{p,k}) \]
by the universal property of the Jacobian.
The latter group is free of finite rank over $\Z$
\cite[\S 19, Theorem~3]{Mum70}.
As in Section~\ref{sub:C}, it follows that $\cM_p$
is a free $\Z[\omega]$-module of finite rank.

\begin{proposition}\label{prop:reduction}
 We have
\[ \rank E(\C(t))\le 2 \rank_{\Z[\omega]} \cM_p . \]
\end{proposition}

\begin{proof}
By Proposition~\ref{prop:sections} it suffices to construct an injective homomorphism of groups
\[
   \mathrm{red}_p\colon\Mor_{\mu_6}(C,A)\hookrightarrow\cM_p .
\]
Every point of $E(\C(t))$ has coordinates in $\ol\Q(t)$: otherwise its orbit under $\Aut(\C)$, acting on the coefficients, would be uncountable, whereas $E(\C(t))$ is finitely generated. Hence there is a number field $L\supset K = \mathbb Q(\zeta)$ over which all $\varphi\in\Mor_{\mu_6}(C,A)$ are defined. Let $\cO_L$ be the ring of integers of $L$.
Choose a prime ideal $\mathfrak p$ of $\cO_L$
lying above $\mathfrak q \subset \Z[\zeta]$.
Let $\cO_{\mathfrak p}$ denote the localization of $\cO_L$
at $\mathfrak p$, and regard its residue field
$\kappa(\mathfrak p)$ as a subfield of $k$.

By \eqref{eq:pcond}, the curve $w^6=f(t)$ admits a
smooth projective model over $\cO_{\mathfrak p}$ with
special fiber $C_p\times_{\FF_p}\kappa(\mathfrak p)$.
Likewise, the equation $v^2=u^3+1$ defines an elliptic
curve over $\cO_{\mathfrak p}$ with special fiber
$A_p\times_{\FF_p}\kappa(\mathfrak p)$, and it is the
N\'eron model of its generic fiber
\cite[\textsection1.2, Proposition~8]{BLR90}.

By the N\'eron mapping property, every morphism
$\varphi\colon C\to A$ defined over $L$ extends uniquely
to a morphism $\widetilde\varphi$ of these
$\cO_{\mathfrak p}$-schemes.
We denote the morphism induced by $\widetilde\varphi$
on the geometric special fibers by
\[ \mathrm{red}_p(\varphi)\colon C_{p,k}\to A_{p,k}. \]
Uniqueness shows that $\mathrm{red}_p$ is additive
and preserves equivariance.

Suppose that $\mathrm{red}_p(\varphi)=0$.
Then the restriction of $\widetilde\varphi$ to the
special fiber is zero, since its base change to $k$
is zero.
The smooth projective model of $C$ over
$\cO_{\mathfrak p}$ has geometrically connected fibers,
since both $f$ and $\bar f$ have simple roots.
Thus the rigidity lemma \cite[Proposition~6.1]{MFK94}
implies that $\widetilde\varphi$ factors through
$\operatorname{Spec}\cO_{\mathfrak p}$.
Restricting to the generic fibers, we see that
$\varphi$ is constant. Since $\varphi$ is equivariant
and $[\zeta]$ fixes only $O$, we have $\varphi=0$.
This proves the injectivity of $\mathrm{red}_p$.
\end{proof}

\subsection{The Cartier operator}

We recall the definition and basic properties of the
Cartier operator (see, e.g., \cite[\S 10]{Ser58}, \cite[Exercises~4.12--4.14]{Sti09}). Let $X$ be a smooth projective curve over $k$ and $t\in k(X)$ a separating element, i.e., $dt\ne0$.
Every rational differential $\xi$ on $X$ can be written uniquely as $\xi=\bigl(a_0^{\,p}+a_1^{\,p}t+\dots+a_{p-1}^{\,p}t^{p-1}\bigr)\,dt$ with $a_i\in k(X)$. The \emph{Cartier operator}
\( \cC\colon\Omega^1_{k(X)/k}\rightarrow \Omega^1_{k(X)/k}
\) is defined by \[\cC(\xi)=a_{p-1}\,dt.\]  We use the same notation $\cC$ for the Cartier operator on different curves when the underlying curve is clear from the context.
The operator $\cC$ does not depend on the choice of $t$ and has the following properties:
\begin{enumerate}[label=\textup{(C\arabic*)},nosep]
\item\label{C1} $\cC$ is additive and $\cC(a^p\xi)=a\,\cC(\xi)$ for $a\in k(X)$;
\item\label{C2} $\cC(t^m\,dt)=t^{(m+1)/p-1}dt$ if $m\equiv-1\pmod p$, and $\cC(t^m\,dt)=0$ for all other integers $m$;
\item\label{C3} $\cC$ preserves holomorphic differentials,
and we have
\[ \cC(\varphi^*\xi)=\varphi^*\cC(\xi) \]
for every morphism of curves $\varphi\colon X\to X'$
and every holomorphic differential $\xi$ on $X'$.
\end{enumerate}

On $A_{p,k}$ we have \[ \eta=\frac{du}{v}
=\frac{v^{p-1}}{v^p}\,du
=v^{-p}(u^3+1)^{(p-1)/2}\,du. \] Hence, by \ref{C1}, we obtain \[ \begin{aligned} \cC(\eta) &=v^{-1}\cC\bigl((u^3+1)^{(p-1)/2}\,du\bigr)\\ &= v^{-1} \sum_{j=0}^{(p-1)/2}
\binom{(p-1)/2}{j}\mathcal C(u^{3j}\,du).
 \end{aligned} \]
Since $3(p-1)/2<2p-1$, only the term with exponent $3j=p-1$ may contribute by \ref{C2} with $t=u$. Indeed, $j = (p-1)/3 \in \Z$ from $p \equiv 1 \bmod 6$, and
\begin{equation}\label{eq:hasse}
  \cC(\eta)=v^{-1}c_p \cC (u^{p-1}du)=v^{-1}c_p du = c_p\,\eta,\qquad c_p=\tbinom{(p-1)/2}{(p-1)/3}\bmod p\ \in\F_p^\times .
\end{equation}
We use the \emph{normalized Cartier operator}
$\cD \coloneqq c_p^{-1}\,\cC$, which satisfies, by \ref{C1} and \eqref{eq:hasse},
\begin{equation} \label{eq:semi} \cD(a\xi)=a^{1/p}\cD(\xi)\quad(a\in k), \qquad  \cD(\eta) =\eta. \end{equation}
For $\varphi\in\cM_p$, define
\[ \partial(\varphi)\coloneqq\varphi^*\eta. \]
Since $\eta$ is holomorphic on $A_{p,k}$,
its pullback $\partial(\varphi)$ is holomorphic
on $C_{p,k}$.
Let $\Omega_p$ denote the space of holomorphic differentials $\xi$ on $C_{p,k}$ with $\delta^*\xi=\bar\zeta\,\xi$.

\begin{lemma}\label{lem:partial}
\textup{(a)} The map $\partial\colon\cM_p\to\Omega_p$ is additive, $\partial([\lambda]\varphi)=\bar\lambda\,\partial(\varphi)$ for $\lambda\in\Z[\omega]$, and $\cD(\partial(\varphi))=\partial(\varphi)$.
\textup{(b)} The kernel of $\partial$ is
$\mathfrak q\cM_p$. Consequently, $\partial$ induces
an injective $\FF_p$-linear map \( \cM_p/\mathfrak q\cM_p \simeq\FF_p^{\,r_p}\hookrightarrow\Omega_p, \) where we put $r_p \coloneqq \rank_{\Z[\omega]} \cM_p .$
\end{lemma}

\begin{proof}
(a) Since $\eta$ is invariant under translations, we have \[ \partial (\varphi + \varphi') = (\varphi+\varphi')^*\eta=\varphi^*\eta+\varphi'^*\eta = \partial(\varphi) + \partial(\varphi'). \] We have $\partial ([\lambda]\varphi) = \varphi^* [\lambda]^* \eta= \varphi^* \bar \lambda \, \eta = \bar \lambda\, \partial (\varphi)$, since  $[\omega]^*\eta=\bar\omega\,\eta$. Moreover, \[ \delta^* \partial(\varphi) = \delta^*\varphi^*\eta=\varphi^*[\zeta]^*\eta=\bar\zeta\,\varphi^*\eta =\bar\zeta\, \partial(\varphi),\] so $\partial(\varphi)\in\Omega_p$. Finally, by \ref{C3} and \eqref{eq:hasse}, $\cD(\partial (\varphi)) = c_p^{-1} \cC(\varphi^*\eta)=\varphi^*\eta = \partial (\varphi)$.

(b) Let $\pi$ be a generator of $\mathfrak q$.
By (a), $\partial([\pi]\varphi)=0$. Conversely let $\varphi=(U,V)\in\cM_p$ be non-zero with $\partial(\varphi)=0$. Then $dU=V\varphi^*\eta=V\partial(\varphi)=0$,
and differentiating $V^2=U^3+1$ gives $dV=0$.
Hence $U=U_1^p$ and $V=V_1^p$ for some
$U_1,V_1\in k(C_{p,k})$.
Taking $p$-th roots in $V^2=U^3+1$, we obtain
$V_1^2=U_1^3+1$, so that $\varphi_1=(U_1,V_1)$
defines a morphism $C_{p,k}\to A_{p,k}$.
Thus \( \varphi=\mathrm F\circ\varphi_1, \)
where $\mathrm F(u,v)=(u^p,v^p)$ is the base change
to $k$ of the Frobenius endomorphism of $A_p$.
Since $\mathrm F$ commutes with $[\zeta]$ and is
injective on $k$-points, the equivariance of $\varphi$
implies that $\varphi_1\in\cM_p$.

We now relate $\mathrm F$ to $[\pi]$.
Since $\Z[\omega]/(\pi)\simeq\FF_p$, we have
$\deg[\pi]=\Nm(\pi)=p$.
Moreover, $[\pi]^*\eta=\bar\pi\,\eta=0$, so $[\pi]$
is inseparable by \cite[II.4.2(c)]{Sil09}.
Since its degree is prime, $[\pi]$ is purely inseparable.
It follows from \cite[II.2.12]{Sil09} that
\( [\pi]=\epsilon\circ\mathrm F \)
for some separable morphism
$\epsilon\colon A_{p,k}\to A_{p,k}$.

Since $\deg\mathrm F=p$, we have $\deg\epsilon=1$.
Thus $\epsilon$ is an automorphism fixing $O$.
As $A_{p,k}$ has $j$-invariant zero and $p>3$, it follows from
\cite[III.10.1]{Sil09} that $\epsilon$ is a power
of $[\zeta]$. In particular, $\epsilon$ commutes
with both $[\zeta]$ and $[\pi]$.
Since $\varphi_1\in\cM_p$ and $\epsilon$ commutes
with $[\zeta]$, we have
$\epsilon^{-1}\circ\varphi_1\in\cM_p$.
Consequently,
\[ \varphi =\mathrm F\circ\varphi_1 =\epsilon^{-1}\circ[\pi]\circ\varphi_1 =[\pi]\circ(\epsilon^{-1}\circ\varphi_1) \in\pi\cM_p. \]

Thus $\ker\partial=\pi\cM_p=\mathfrak q\cM_p$.
By (a), the induced injection
$\cM_p/\mathfrak q\cM_p\hookrightarrow\Omega_p$
is linear over $\Z[\omega]/\mathfrak q\simeq\FF_p$.
Since $\cM_p$ is a free $\Z[\omega]$-module of rank $r_p$,
we have
\[ \cM_p/\mathfrak q\cM_p \simeq(\Z[\omega]/\mathfrak q)^{r_p} \simeq\FF_p^{\,r_p}. \]
\end{proof}

\begin{lemma}\label{lem:basis}
The differentials $\xi_j=t^{\,j-1}\,dt/w^5$, $1\le j\le179$, form a basis of $\Omega_p$, and
\[ \cD(\xi_j)=\sum\nolimits_{i=1}^{179}m_{ij}\,\xi_i,\qquad m_{ij}=c_p^{-1}\cdot\bigl[t^{\,pi-j}\bigr]\,\bar  f(t)^{5(p-1)/6}  \in\F_p , \]
where $[t^n]g$ denotes the coefficient of $t^n$ in a polynomial $g$.
\end{lemma}

\begin{proof}
Since $\bar f$ has simple roots, the polynomial
$X^6-\bar f(t)$ is irreducible over $k(t)$ by
Eisenstein's criterion at any root of $\bar f$.
As $\delta^*$ fixes $t$ and has order six, the extension
$k(C_{p,k})/k(t)$ is cyclic of degree six with
Galois group generated by $\delta^*$.
In particular, its fixed field is $k(t)$, i.e.,
we have
\[ k(C_{p,k})^{\langle\delta^*\rangle}=k(t). \]

Let $\xi$ be a rational differential on $C_{p,k}$
satisfying $\delta^*\xi=\bar\zeta\,\xi$.
Since the space of rational differentials
on $C_{p,k}$ is one-dimensional over $k(C_{p,k})$, we have
\[ \frac{\xi}{dt/w^5}\in k(C_{p,k}). \]
Since $\delta^*(dt/w^5)=\bar\zeta\,dt/w^5$, we obtain
\[ \delta^* \left ( \frac{\xi}{dt/w^5} \right ) =\frac{\delta^*\xi}{\delta^*(dt/w^5)} = \frac{\xi}{dt/w^5}. \]
Hence $\dfrac{\xi}{dt/w^5} \in k(t)$, and $\xi$ has the form
$\ell(t)\,dt/w^5$ with $\ell\in k(t)$.

We now determine when $\xi$ is holomorphic.
Let $P=(a,b)$ be a finite point of $C_{p,k}$.
If $b\ne0$, then $t-a$ is a local parameter at $P$,
so $dt/w^5$ is regular and nonzero at $P$.
If $b=0$, then $a$ is a simple root of $\bar f$,
and $w$ is a local parameter at $P$.
Differentiating $w^6=\bar f(t)$, we obtain
\[ \frac{dt}{w^5}=\frac{6}{\bar f'(t)}\,dw, \]
which is again regular and nonzero at $P$.
Thus $\xi$ is regular at all finite points if and only
if $\ell(t)$ is a polynomial.

To examine the points over $t=\infty$, put
$s=1/t$ and $z=w/t^{36}$. Since $\bar f$ is monic
of degree $216$, the equation
\[ z^6=s^{216}\bar f(1/s) \]
reduces to $z^6=1$ at $s=0$.
Thus there are six points over $t=\infty$, at each
of which $s$ is a local parameter and $z$ is a unit.
Since
\[ \frac{dt}{w^5} =-\frac{s^{5\cdot36-2}}{z^5}\,ds =-\frac{s^{178}}{z^5}\,ds, \]
the differential $dt/w^5$ vanishes to order $178$
at each of these points.
Consequently, $\xi=\ell(t)\,dt/w^5$ is holomorphic
if and only if $\ell(t)$ is a polynomial of degree
at most $178$. This proves that the differentials
$\xi_j$, $1\le j\le179$, form a basis of $\Omega_p$.

It remains to compute $\cD(\xi_j)$ for $1\le j\le179$.
Write
\[ g(t)\coloneqq\bar f(t)^{5(p-1)/6} =\sum_{n=0}^{180(p-1)}a_n t^n, \qquad a_n\in\FF_p, \]
where $\deg g=216\cdot5(p-1)/6=180(p-1)$.
Since $w^6=\bar f(t)$, we have
\[ w^{-5}=w^{-5p}w^{5(p-1)} =w^{-5p}g(t). \]
Thus, by \ref{C1} and the $\FF_p$-linearity of $\cC$,
we obtain
\[ \begin{aligned} \cC(\xi_j) &=\cC\bigl(w^{-5p}g(t)t^{j-1}\,dt\bigr) =w^{-5}\cC\bigl(g(t)t^{j-1}\,dt\bigr)\\ &=w^{-5}\sum_{n=0}^{180(p-1)} a_n\,\cC(t^{n+j-1}\,dt). \end{aligned} \]
By \ref{C2}, only the terms with
$n+j-1\equiv-1\pmod p$ contribute.
Writing $n=pi-j$ for some $i\ge1$, we have
\[ \cC(t^{n+j-1}\,dt) =\cC(t^{pi-1}\,dt)=t^{i-1}\,dt. \]
Moreover, since $1\le j\le179$, we have
\[ pi=n+j\le180(p-1)+179=180p-1, \]
so that $i\le179$. Consequently,
\[ \cC(\xi_j) =w^{-5}\sum_{i=1}^{179} \left (\bigl[t^{pi-j}\bigr]g(t)\right )\,t^{i-1}\,dt=\sum_{i=1}^{179} \left ( \bigl[t^{pi-j}\bigr]g(t) \right ) \,\xi_i. \]
Multiplying by $c_p^{-1}$, we obtain the asserted
formula for $\cD(\xi_j)$.

\end{proof}

\subsection{Frobenius and characteristic polynomials}
The curves $C_p$, $A_p$ and the automorphisms $\delta$, $[\zeta]$, $[\omega]$ are defined over $\F_p$. Let $\boldsymbol{\sigma}_p\colon k\to k$ be the Frobenius automorphism
given by $a\mapsto a^p$.
For $\varphi\in\cM_p$, let $\varphi^{\boldsymbol{\sigma}_p}$ be the
morphism obtained by applying $\boldsymbol{\sigma}_p$ to the
coefficients of the rational functions defining
$\varphi$, leaving $t$ and $w$ unchanged.
The map $\boldsymbol{\sigma}_p\colon\cM_p\to\cM_p$,
$\varphi\mapsto\varphi^{\boldsymbol{\sigma}_p}$, is a
$\Z[\omega]$-linear automorphism.
Since $\cM_p$ is finitely generated, its generators
are defined over a common finite extension
$\FF_{p^n}$ of $\FF_p$ for some $n\ge1$.
Hence $\boldsymbol{\sigma}_p^n$ acts trivially on $\cM_p$,
so $\boldsymbol{\sigma}_p$ has finite order.

Let \[ B_p(X) \coloneqq \det\bigl(X-\boldsymbol{\sigma}_p\bigr)\in\Z[\omega][X] \]
be the characteristic polynomial of $\boldsymbol{\sigma}_p$. It is monic of degree $r_p$, and all its roots are roots of unity. We denote by $\ol{B}_p\in\F_p[X]$ the reduction of $B_p$ modulo $\mathfrak q$. Let $\mathsf L_p\colon\Omega_p\to\Omega_p$ be the
$k$-linear map whose matrix with respect to the basis
$(\xi_j)$ of Lemma~\ref{lem:basis} is
$\sM_p=(m_{ij})_{1\le i,j\le179}$.
The maps $\mathsf L_p$ and $\cD$ agree on the basis
elements $\xi_j$, but $\cD$ is not linear
over $k$. More precisely, for $\xi=\sum_jc_j\xi_j\in\Omega_p$ with
$c_j\in k$, put
\[ \xi^{\boldsymbol{\sigma}_p}\coloneqq\sum_jc_j^p\xi_j. \]
Since $m_{ij}\in\FF_p$, we have
\begin{equation} \label{eq:cD}
  \bigl(\cD(\xi)\bigr)^{\boldsymbol{\sigma}_p}
  =\sum_i\biggl(\sum_jm_{ij}c_j^{1/p}\biggr)^p\xi_i
  =\sum_i\biggl(\sum_jm_{ij}c_j\biggr)\xi_i
  =\mathsf L_p(\xi).
\end{equation}
In particular, if $\cD(\xi)=\xi$, then
$\mathsf L_p(\xi)=\xi^{\boldsymbol{\sigma}_p}$.
Let
\begin{equation} \label{eq:Psi}
  \Psi_p(X)\coloneqq\det(X-\mathsf L_p)\in\FF_p[X]
\end{equation}
be its characteristic polynomial.

\begin{proposition}\label{prop:divides}
The polynomial $\ol{B}_p(X)$ divides $\Psi_p(X)$ in $\F_p[X]$.
\end{proposition}

\begin{proof}
Let $\mathcal U_p$ be the $k$-subspace of $\Omega_p$
spanned by $\partial(\cM_p)$.
We shall show that $\mathcal U_p$ is stable under
$\mathsf L_p$ and that the characteristic polynomial
of $\mathsf L_p|_{\mathcal U_p}$ is $\ol{B}_p(X)$.

Let $\varphi=(U,V)\in\cM_p$ be nonconstant, and write
\[ \partial(\varphi)=\frac{dU}{V} =\sum_jc_j\xi_j.
\]
Since $\boldsymbol{\sigma}_p$ fixes $t$ and $w$ and commutes with
differentiation with respect to $t$, applying $\boldsymbol{\sigma}_p$
to the identity
\( \displaystyle{
  \dfrac{1}{V}\dfrac{dU}{dt}
  =\sum_jc_j\dfrac{t^{j-1}}{w^5}}
\)
\ gives \
\( \displaystyle{
  \dfrac{1}{V^{\boldsymbol{\sigma}_p}}\dfrac{dU^{\boldsymbol{\sigma}_p}}{dt}
  =\sum_jc_j^p\dfrac{t^{j-1}}{w^5}.}
\)
Hence
\[
  \partial(\varphi^{\boldsymbol{\sigma}_p})
  =\frac{d(U^{\boldsymbol{\sigma}_p})}{V^{\boldsymbol{\sigma}_p}}
  =\sum_jc_j^p\xi_j
  =\partial(\varphi)^{\boldsymbol{\sigma}_p}.
\]
Moreover, $\partial(\varphi)$ is fixed by $\cD$
by Lemma~\ref{lem:partial}(a). Consequently, by \eqref{eq:cD}, we have
\begin{equation} \label{eq:par} \mathsf L_p \bigl(\partial(\varphi)\bigr) = \bigl(\cD (\partial(\varphi)) \bigr)^{\boldsymbol{\sigma}_p} =\partial(\varphi)^{\boldsymbol{\sigma}_p} =\partial(\varphi^{\boldsymbol{\sigma}_p}). \end{equation}
Hence the $k$-subspace $\mathcal U_p$ of $\Omega_p$ spanned by
$\partial(\cM_p)$ is stable under $\mathsf L_p$.

Let $\varphi_1,\dots,\varphi_{r_p}$ be a basis of the
$\Z[\omega]$-module $\cM_p$, and put
$\xi_j'=\partial(\varphi_j)$ for $1\le j\le r_p$.
Since the residue classes of the $\varphi_j$ form
an $\FF_p$-basis of $\cM_p/\mathfrak q\cM_p$,
Lemma~\ref{lem:partial}(b) implies that
$\xi_1',\dots,\xi_{r_p}'$ form an $\FF_p$-basis
of $\partial(\cM_p)$.
We claim that $\xi_1',\dots,\xi_{r_p}'$ are also
linearly independent over $k$.
Otherwise, choose a nontrivial relation
\[
  \sum_ja_j\xi_j'=0,\qquad a_j\in k,
\]
with the smallest possible number of nonzero
coefficients. After dividing by one of the nonzero
coefficients, we may assume that one of the $a_j$
equals $1$. Since each $\xi_j'$ is fixed by $\cD$,
applying $\cD$ to this relation gives
\[
  \sum_ja_j^{1/p}\xi_j'=0.
\]
Subtracting the two relations, we obtain
\[
  \sum_j(a_j-a_j^{1/p})\xi_j'=0.
\]
As at least one nonzero coefficient of the original
relation becomes zero, the minimality assumption
implies that $a_j=a_j^{1/p}$ for all $j$.
Thus $a_j\in\FF_p$ for all $j$, contradicting
the linear independence of the $\xi_j'$ over $\FF_p$.
This proves that $\xi_1',\dots,\xi_{r_p}'$ form
a $k$-basis of $\mathcal U_p$.

Finally, write
\[
  \varphi_j^{\,\boldsymbol{\sigma}_p}=\sum_i[s_{ij}]\varphi_i,
  \qquad s_{ij}\in\Z[\omega],
\]
so that $B_p(X)=\det(X-(s_{ij}))$.
By \eqref{eq:par} and
Lemma~\ref{lem:partial}(a), we have
\[
\begin{aligned}
  \mathsf L_p(\xi_j') &= \mathsf L_p(\partial(\varphi_j))=\partial(\varphi_j^{\,\boldsymbol{\sigma}_p})=\partial\biggl(\sum_i[s_{ij}]\varphi_i\biggr)=\sum_i\bar s_{ij}\,\xi_i'.
\end{aligned}
\]
Thus the matrix of $\mathsf L_p|_{\mathcal U_p}$ with respect to
the basis $(\xi_j')$ is $(\bar s_{ij})$.
Since taking determinants commutes with reduction
modulo $\mathfrak q$, the characteristic polynomial
of $\mathsf L_p|_{\mathcal U_p}$ is
\[
  \det(X-(\bar s_{ij}))=\ol{B}_p(X).
\]
As $\mathcal U_p$ is stable under $\mathsf L_p$, this polynomial
divides the characteristic polynomial $\Psi_p(X)$
of $\mathsf L_p$ in $k[X]$. Since both polynomials
have coefficients in $\FF_p$, the divisibility
also holds in $\FF_p[X]$.
\end{proof}

\subsection{Cyclotomic factors and the upper bound}

For each integer $n\ge1$, let $\Phi_n$ denote the
$n$-th cyclotomic polynomial and $\ol\Phi_n$ its
reduction modulo $p$.
Since $B_p(X)$ has coefficients in $\Z[\omega]$
and all its roots are roots of unity, we need to
consider the irreducible factors of cyclotomic
polynomials over $K=\Q(\omega)$.
Recall that $\Phi_n$ is irreducible over $K$ if
$3\nmid n$ and splits into two irreducible factors
of equal degree over $K$ if $3\mid n$.
This motivates the following definition.

For each integer $n\ge1$ not divisible by $p$, we define a set $\fF_n$ of one or two monic polynomials in $\F_p[X]$ as follows: \[
  \fF_n \coloneqq \begin{cases}
   \{\ol\Phi_n\}&\text{if }3\nmid n,\\[2pt]
   \bigl\{\gcd\bigl(\ol\Phi_n,\ X^{n/3}-\bar\omega\bigr),\
      \gcd\bigl(\ol\Phi_n,\ X^{n/3}-\bar\omega^2\bigr)\bigr\}
     &\text{if }3\mid n .\end{cases}
\]
Since $p\nmid n$, the roots of $\ol\Phi_n$ in $k$ are the primitive $n$-th roots of unity, each with multiplicity one. If $3\mid n$, then $z^{n/3}$ is a primitive cube
root of unity for every primitive $n$-th root of
unity $z$.
Thus the roots of the two polynomials in $\fF_n$
are precisely the primitive $n$-th roots of unity
satisfying $z^{n/3}=\bar\omega$ and
$z^{n/3}=\bar\omega^2$, respectively.
Since the map $z\mapsto z^{-1}$ interchanges
these two sets of roots, the two polynomials in
$\fF_n$ have the same degree.
As their product is $\ol\Phi_n$, we obtain
\begin{equation}\label{eq:3dn}
  \deg F=\tfrac12\phi(n)
  \qquad\text{for all } F\in\fF_n
\quad  \text{ if } 3\mid n.
\end{equation}
Let $$\fF\coloneqq \bigcup_{p\,\nmid\,n}\fF_n.$$ Then any two distinct elements of $\fF$ are coprime.

The following lemma is a standard consequence of the
factorization of cyclotomic polynomials over $K$
and their reduction modulo $p$. We include its proof for completeness.

\begin{lemma}\label{lem:cyclo}
Let $g\in K[X]$ be a monic irreducible polynomial whose roots are roots of     unity. Then $g\in\Z[\omega][X]$, and its reduction $\bar g$ modulo $\mathfrak q$ is a  power of an element of $\fF$.
\end{lemma}

\begin{proof}
Since the roots of $g$ are roots of unity, they are
algebraic integers. As $g$ is monic, its coefficients
are also algebraic integers and hence belong to
$\cO_K=\Z[\omega]$.

Let $m$ be the order of a root $z$ of $g$.
Since $g$ is irreducible over $K$, it divides
$\Phi_m$ in $K[X]$.
Write $m=p^bm_0$ with $b\ge0$ and $p\nmid m_0$.
By the standard identity
\cite[\S 5, (5.1)]{Conrad},
we have
\begin{equation}\label{eq:phipb}
  \ol\Phi_m=\ol\Phi_{m_0}^{\,\phi(p^b)}.
\end{equation}

Suppose first that $3\nmid m$.
Since $\gcd(3,m)=1$, the product $\omega z$ is a
primitive $3m$-th root of unity, and hence
$K(z)=\Q(\omega, z) =\Q(e^{2\pi i/(3m)})$.
By the tower law, we have
\[
  \deg g=[K(z):K] = \frac{[K(z):\Q]}{[K:\Q]}
  =\frac{\phi(3m)}{2}
  =\phi(m)=\deg\Phi_m.
\]
Thus $g=\Phi_m$, and by \eqref{eq:phipb} we obtain
\[
  \bar g=\ol\Phi_{m_0}^{\,\phi(p^b)},
  \qquad \ol\Phi_{m_0}\in\fF_{m_0}\subseteq\fF.
\]

Suppose now that $3\mid m$. Then $3\mid m_0$.
Since $\Q(z)$ contains $K$, we have $\Q(z)=K(z)$ and
\[
  \deg g=[K(z):K]=\frac{[\Q(z):\Q]}{[K:\Q]} =\frac12\phi(m).
\]
Moreover, $z^{m/3}=\omega^j$ for some $j\in\{1,2\}$,
so $g$ divides $X^{m/3}-\omega^j$.
Reducing modulo $\mathfrak q$, we obtain
\[
  \bar g\mid X^{m/3}-\bar\omega^j.
\]
Since $\bar\omega\in\FF_p$, we have
\[
  X^{m/3}-\bar\omega^j
  =\bigl(X^{m_0/3}-\bar\omega^j\bigr)^{p^b}.
\]
On the other hand, reducing
$g\mid\Phi_m$ modulo $\mathfrak q$ and applying
\eqref{eq:phipb}, we obtain
\[
  \bar g\mid\ol\Phi_{m_0}^{\,\phi(p^b)}.
\]
Since $\ol\Phi_{m_0}$ is squarefree, the two
divisibility relations imply that
\[
  \bar g\mid F_j^{\,\phi(p^b)},
  \qquad
  F_j=\gcd(\ol\Phi_{m_0},X^{m_0/3}-\bar\omega^j)
  \in\fF_{m_0}.
\]
Finally, by \eqref{eq:3dn}, we have
\[
  \deg\bar g
  =\frac12\phi(m)
  =\frac12\phi(m_0)\phi(p^b)
  =\deg F_j^{\,\phi(p^b)}.
\]
As both polynomials are monic, we conclude that
\[
  \bar g=F_j^{\,\phi(p^b)},
  \qquad F_j\in\fF_{m_0}\subseteq\fF.
\]
\end{proof}

Recall from \eqref{eq:Psi} that $\Psi_p$ is the
characteristic polynomial of $\mathsf L_p$ on the
$179$-dimensional $k$-vector space $\Omega_p$.
For $F\in\fF$ let $e_p(F)\ge0$ be the largest integer such that $F^{e_p(F)}$ divides $\Psi_p$.

\begin{proposition}\label{prop:capacity}
We have
\begin{equation}\label{eq:capacity}
    r_p\ \le\ \sum\nolimits_{F\in\fF}e_p(F)\,\deg F .
\end{equation}
Moreover, if $F\in\fF_n$ and $e_p(F)\ge1$, then
$n<1790$.
\end{proposition}

\begin{proof}
The automorphism $\boldsymbol{\sigma}_p$ of $\cM_p$ has finite order, so $B_p$ is a product of monic irreducible polynomials $g\in K[X]$ whose roots are roots of unity. By Lemma~\ref{lem:cyclo}, $\ol{B}_p=\prod_{F\in\fF}F^{a_F}$ with $\sum_Fa_F\deg F=\deg B_p=r_p$. By Proposition~\ref{prop:divides} this product divides $\Psi_p$, and since the elements of $\fF$ are pairwise coprime, $a_F\le e_p(F)$ for all $F$. This proves \eqref{eq:capacity}.

Let $F\in\fF_n$ and suppose that $e_p(F)\ge1$,
so that $F$ divides $\Psi_p$.
By the definition of $\fF_n$ and \eqref{eq:3dn},
we have
\[
  \frac12\deg\Phi_n\le\deg F\le\deg\Psi_p=179.
\]
Hence $\deg \Phi_n = \phi(n)\le358$.
If $n$ has at least five distinct prime factors, then
\[
  \phi(n)\ge(2-1)(3-1)(5-1)(7-1)(11-1)
  =480>358,
\]
a contradiction.
Thus $n$ has at most four distinct prime factors.
Let $\ell_1<\cdots<\ell_r$ be the distinct prime
divisors of $n$.
Since \(n/\phi(n)\) depends only on the distinct prime divisors of \(n\), regardless of their multiplicities, we have
\[
  \frac{n}{\phi(n)}
  =\prod_{i=1}^r\frac{\ell_i}{\ell_i-1}
  \le\frac21\cdot\frac32\cdot\frac54\cdot\frac76
  =\frac{35}{8}<5.
\]
It follows that $n<5\phi(n)\le5\cdot358=1790$.
\end{proof}

\begin{proposition}\label{prop:upper}
We have $$\rank E(\C(t))\le 76.$$
\end{proposition}

\begin{proof}
By Propositions~\ref{prop:reduction} and~\ref{prop:capacity},
it suffices to find a prime $p$ satisfying \eqref{eq:pcond}
for which
\begin{equation} \label{eq:Fdeg}
  \sum_{F\in\fF}e_p(F)\deg F\le 38.
\end{equation}
By Proposition~\ref{prop:capacity}, only the terms
corresponding to $F\in\fF_n$ with $n<1790$ can
contribute to the sum on the left-hand side of
\eqref{eq:Fdeg}. We can therefore evaluate this
finite sum by computer.
We first compute $\bar f$ from \eqref{eq:recursion}
and \eqref{eq:f}, followed by the power
$\bar f^{\,5(p-1)/6}$, the matrix $\sM_p$,
and its characteristic polynomial $\Psi_p$.
We then compute the multiplicities $e_p(F)$ for all
$F\in\fF_n$ with $n < 1790$ and $p\nmid n$.
We carried out these computations using
\textsc{Magma}~\cite{BCP97} in less than a second.
The primes $31$, $43$, and $73$ all satisfy
\eqref{eq:pcond} and give the same bound.
We present the results for $p=73$.

In this case, $\bar\omega\in\{8,64\}\subset\FF_{73}$,
and the elements $F\in\fF$ with $e_{73}(F)>0$
are given by
\[
\begin{array}{c|c|c}
  n & F\in\fF_n & e_{73}(F)\\
  \hline
  4  & X^2+1  & 4\\
  12 & X^2+64 & 6\\
  36 & X^6+64 & 3
\end{array}
\]
Consequently,
\[
  \sum_{F\in\fF}e_{73}(F)\deg F
  =4\cdot2+6\cdot2+3\cdot6=38.
\]
It follows that
\[
  \rank E(\C(t))\le 2 \, r_{73}\le 2\cdot38=76.
\]
\end{proof}

Propositions~\ref{prop:lower} and~\ref{prop:upper} give
$\rank E(\C(t))=76$, proving Theorem~\ref{thm:main}.

\begin{proof}[Proof of Theorems~\ref{thm:upstairs} and~\ref{thm:twist}]
By~\eqref{eq:two-ranks} and Theorem \ref{thm:main}, $\dim_K\tW^\flat_+=38$, which equals
$\dim_K N^\iota$ by
Proposition~\ref{prop:lower}. Hence $\tW^\flat_+=N^\iota$.
Thus $x+\iota^*x\in N$ for every $x\in\tW^\flat$, so $\iota^*$ acts by $-1$ on
\[
  \tW^\flat/N=\bigoplus_{Q\in A[2\beta]}\tW^\flat_Q/N_Q,
\]
where we put $N_Q=0$ for the seven points $Q$ not listed in \eqref{eqn_nonzero}.
Suppose the $Q$-summand is nonzero. Since $\iota^*$ sends it to
the $(-Q)$-summand by Proposition~\ref{prop:decomp}, we have $Q=-Q$.

Via $\pi_Q^*$ this summand is $W_Q^\flat/\cP_Q$, where we put
$\cP_O=0$. By Proposition~\ref{prop:pure}(ii), $H_Q$ acts on this
quotient. The action is faithful since the center acts by distinct
scalars and every noncentral element has trace zero
(Lemma~\ref{lem:reps}).

By Lemma~\ref{lem:iota}, $\bar\iota_Q$ covers $R\mapsto -R-2S_Q$.
Thus it conjugates a lift of $\tau_b$ to a lift of $\tau_{-b}$.
Since $\bar\iota_Q^*$ acts by $-1$ on the quotient, these two lifts
act identically. Faithfulness would then give $b=-b$ for every
$b\in A[6]$, a contradiction.

Thus $\tW^\flat=N$ and $\dim_K\tW^\flat_-=72-38=34$.
The ranks of $\widetilde S\to A$ and of the quadratic twist are
therefore $144$ and $68$, respectively, by Section~\ref{sub:descent}.
\end{proof}

\section{Properties of $f_{216}
(t)$}\label{sec_properties}
 We defined the polynomial $f_{216}(t)$ in Section \ref{sec_prepare}. In this section, we study the properties of $f_{216}(t)$, and show that $S$ is obtained from a rational elliptic surface by a tower of base changes along Latt\`es maps.

 \subsection{A recursion formula}
 We use formula \eqref{eqn_sqrt(-3)_on_x} for Latt\`es maps to give a recursive formula for $f_{216}(t)$.

 \begin{proposition}\label{prop_recursion}
     The polynomial $f_{216}(t)$ lies in $\Z[t]$. More explicitly, put $A_0=t(t^3-8)$, $B_0=4(t^3+1)$ and, for
     $i=0,1,2$, define $A_{i+1},B_{i+1}\in\Z[t]$
recursively by
\begin{equation}\label{eq:recursion}
  A_{i+1}=A_i^3+4B_i^3,\qquad
  B_{i+1}=-3A_i^2B_i.
\end{equation}

Then we have
\begin{equation}\label{eq:f}
   f_{216}(t)=A_3^2+2A_3B_3-2B_3^2\ \in\Z[t].
\end{equation}
 \end{proposition}
\begin{proof}
    We first factor the isogeny $[12\beta]$ by
    $$A\xrightarrow{[6\beta]}A\xrightarrow{[2]}A.$$
    So $\tD=[6\beta]^{-1}\circ[2]^{-1}(T)$. Recall that $T=(-1,0)$. Since $T=-T$, the four points in $[2]^{-1}(T)$ form two pairs under negation. Their two $u$-coordinates are $-1\pm \sqrt{3}$, i.e., the roots of the numerator of the following expression
    \begin{equation}\label{eqn_L_2+1}
      L_2(z)+1=\frac{(z^2+2z-2)^2}{4(z^3+1)}.
    \end{equation}

    Consequently, $D$ is the inverse image of $-1\pm \sqrt{3}$ under the Latt\`es map $L_{6\beta}$. As $2\beta^3=-6\beta$, formula \eqref{eqn_sqrt(-3)_on_x} gives
    $$L_{6\beta}=L_{\beta}\circ L_{\beta}\circ L_{\beta}\circ L_2=A_3/B_3.$$
    Finally, by \eqref{eqn_L_2+1}, any $t\in D=L_{12\beta}^{-1}(-1)$ satisfies $$L_{6\beta}(t)^2+2L_{6\beta}(t)-2=0.$$
    Using the recursion formula and clearing the denominator, we obtain \eqref{eq:f}.
\end{proof}

\begin{figure}[h!]
\centering
\includegraphics[width=0.7\textwidth]{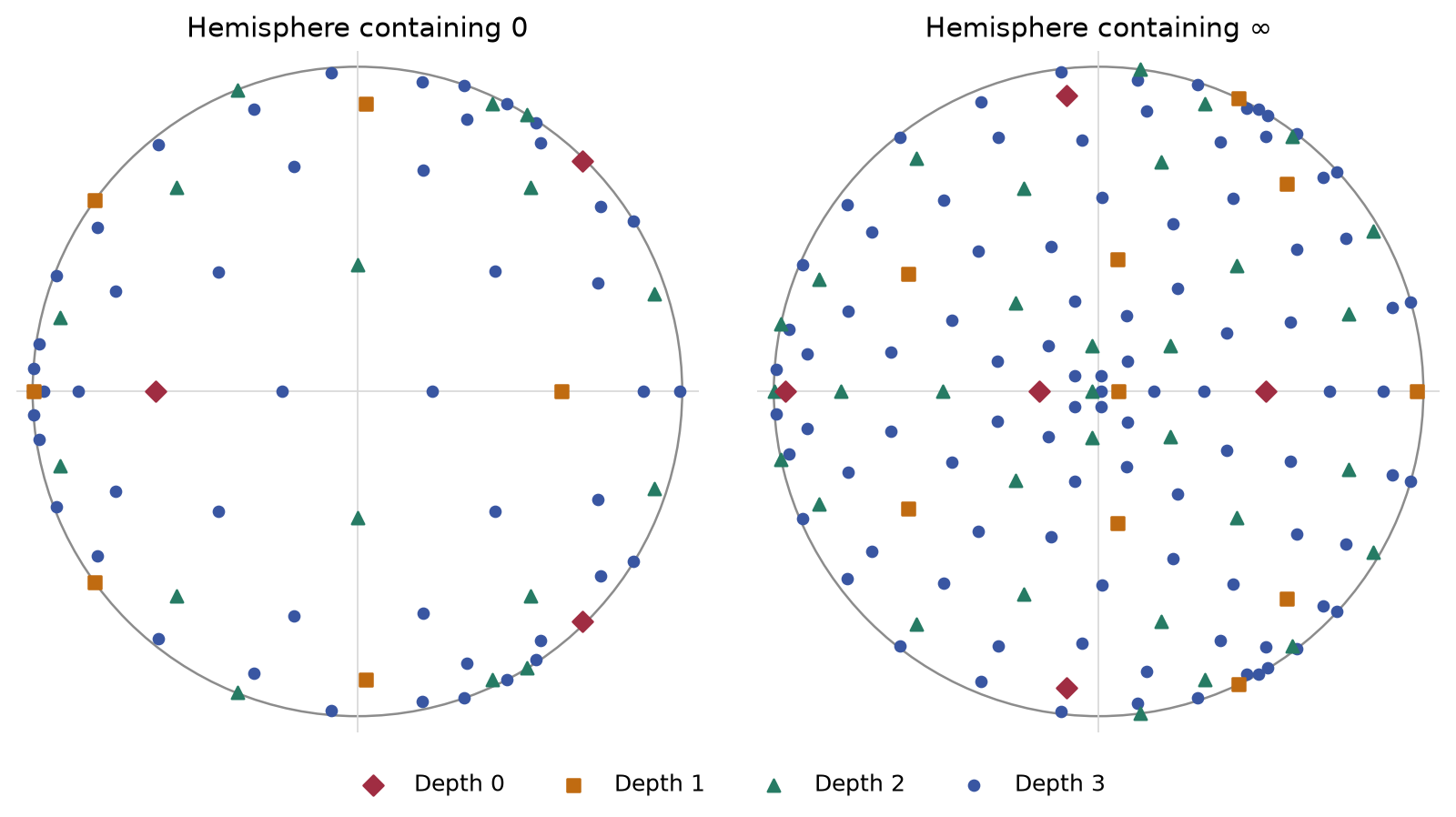}
\caption{The roots of $f_{216}(t)$ on $\mathbb P^1$}
\label{f_216 roots}
\end{figure}

As a consequence, the polynomial $f_{216}(t)$ begins with
$t^{216}-216\,t^{215}+ \cdots$, and $f_{216}(0)=2^{144}$. All its coefficients are listed in Table~\ref{tab:coeff}. Figure \ref{f_216 roots} shows its roots on the sphere $\mathbb P^1\cong \mathbb S^2$.

In fact, the polynomial $f_{216}(t)$ factors over $\Z$ into a product of four irreducible polynomials
$$f_{216}(t)=f_{8}(t)f_{16}(t)f_{48}(t)f_{144}(t),$$
where the subscript denotes the degree.
The roots of these irreducible factors
are the $8$ depth $0$ points, $16$ depth $1$ points,
$48$ depth $2$ points, and $144$ depth $3$ points respectively. Here the depth is defined as follows. For $0\le i\le 3$, put
\begin{equation}\label{eqn_depth}
    f_{8\cdot 3^i}(t):=A_i^2+2A_iB_i-2B_i^2,\qquad D_i:=u\big ([4\beta^i]^{-1}(T) \big )\subset \mathbb P^1.
\end{equation}
As in the proof of Proposition \ref{prop_recursion}, we have $L_{2\beta^i}=A_i/B_i$, and $f_{8\cdot 3^i}$ is the monic polynomial of degree $8\cdot 3^i$ whose zero set is $D_i$. Since $[\beta]T=T$, we have
$$D_0\subset D_1\subset D_2\subset D_3=D$$
and the Latt\`es map $L_{\beta}$ maps $D_{i+1}$ onto $D_i$ and $D_0$ onto itself. We say a point of $D$ has \textit{depth} $i$ if it lies in $D_i\setminus D_{i-1}$. Equivalently, $i$ is the least number of the iterations of $L_{\beta}$ needed to bring the point into $D_0$. In terms of \eqref{eqn_depth}, the four irreducible factors are
$$f_8,\qquad f_{16}=f_{24}/f_8,\qquad f_{48}=f_{72}/f_{24},\qquad f_{144}=f_{216}/f_{72}.$$

\begin{remark}\normalfont
The translations by $A[2]$ commute with $[-1]$ and preserve $\tD$. Hence they induce a Klein four-group of Möbius maps preserving the 216 points of $D$.
\end{remark}

\subsection{A tower of base change}
We now interpret the recursion formula in Proposition \ref{prop_recursion} geometrically. The surface $S$ is obtained from a rational elliptic surface by three successive base changes along Latt\`es maps.
\subsubsection*{The rational elliptic surface.}
Let $X_1\to \mathbb P_z^1$ be the elliptic surface
\begin{equation}
    X_1:\ y^2=x^3+g(z),\qquad g(z)=(z^2+2z-2)(z^4-8z^3-8z-8).
\end{equation}

The sextic polynomial $g$ arises as follows. By \eqref{eqn_L_2+1}, the roots of $z^2+2z-2$ are the $u$-coordinates of the four points of $[2]^{-1}(T)$. Taking their inverse image under $L_{\beta}$, i.e., substituting \eqref{eqn_sqrt(-3)_on_x} and clearing the denominator, we get
\begin{equation}\label{eqn_g(z)}
    g(z)=(z^3+4)^2+2(z^3+4)(-3z^2)-2(-3z^2)^2.
\end{equation}

 Thus the six roots of $g$ are the $u$-coordinates of the twelve points of $[2\beta]^{-1}(T)$, i.e., they are $L_{2\beta}^{-1}(-1)$. Hence $X_1\to \mathbb P^1$ is a rational elliptic surface with six II fibers. Thus by the Shioda--Tate formula, it has Mordell--Weil rank $8$.

\subsubsection*{The tower.}
Recall the polynomials $f_{24}$, $f_{72}$, $f_{216}$ from \eqref{eqn_depth}, and let $S_1,S_2,S_3$ be the isotrivial elliptic surfaces
$$S_1:\ y^2=x^3+f_{24}(t),\qquad S_2:\ y^2=x^3+f_{72}(t),\qquad S_3:\ y^2=x^3+f_{216}(t).$$

\begin{proposition}
    For $i=0,1,2$, we have
\begin{equation}\label{eqn_base_change_f}
    f_{8\cdot 3^{i+1}}(t)=B_i(t)^6g\big (A_i(t)/B_i(t)\big),\qquad A_i/B_i=L_{2\beta^i}.
\end{equation}
    Consequently, $S_{i+1}$ is the pullback of $X_1$ under the Latt\`es map $L_{2\beta^i}$, and the three surfaces fit into a tower of base changes

\[
\begin{tikzcd}[column sep=huge, row sep=large]
S=S_3
  \arrow[r]
  \arrow[d]
&
S_2
  \arrow[r]
  \arrow[d]
&S_1
  \arrow[r]
  \arrow[d]
&X_1
  \arrow[d]
\\
\mathbb P^1_{t_3} \arrow[r,"L_{\beta}","\text{3-to-1}"']
&
\mathbb P^1_{t_2} \arrow[r,"L_{\beta}","\text{3-to-1}"']
&
\mathbb P^1_{t_1} \arrow[r,"L_{2}","\text{4-to-1}"']&
\mathbb P^1_z.
\end{tikzcd}
\]
The composition of the bottom is $L_{2\beta^2}=L_6$. In particular, $S$ is the pullback of the rational elliptic surface $X_1$ under the Latt\`es map $L_6:\mathbb P^1_{t_3}\to \mathbb P^1_z$ of degree 36.
\end{proposition}

\begin{proof}
    By \eqref{eqn_g(z)}, for any polynomials $A,B$, we have
    $$B^6g(A/B)=(A^3+4B^3)^2+2(A^3+4B^3)(-3A^2B)-2(-3A^2B)^2.$$
For $(A,B)=(A_i,B_i)$, the right-hand side is $A_{i+1}^2+2A_{i+1}B_{i+1}-2B_{i+1}^2=f_{8\cdot 3^{i+1}}$ by the recursion formula \eqref{eq:recursion}. Moreover, $A_0/B_0=L_2$ and $A_{i+1}/B_{i+1}=L_{\beta}(A_i/B_i)$ by \eqref{eqn_sqrt(-3)_on_x}, so $A_i/B_i=L_{2\beta^i}$. This proves \eqref{eqn_base_change_f}.

The substitution $(x,y)\mapsto(B_i^2x,B_i^3y)$ identifies the generic fiber of
$S_{i+1}$ with the pullback of the generic fiber of $X_1$ under
$L_{2\beta^i}$. The fiber product $X_1\times_{\PP^1_z}\PP^1_t$ is smooth,
because $X_1\to\PP^1_z$ is smooth away from the six singular fibers and
$L_{2\beta^i}$ is unramified over the corresponding points of $\PP^1_z$: its
critical values lie in $u(A[2])$, which contains no root of $g$. All fibers of
the fiber product are irreducible, so it is relatively minimal, and therefore
it is $S_{i+1}$.
\end{proof}
\subsubsection*{Mordell--Weil ranks}
The invariants of the four surfaces are listed in Table~\ref{tab:tower_invariants}.

\begin{table}[ht]
\centering
\begin{tabular}{lcccc}
\toprule
Surface & $X_1$ & $S_1$ & $S_2$ & $S_3=S$ \\
\midrule
Base change from $X_1$ & -- & $L_2$ & $L_{2\beta}$ & $L_6$ \\
Degree of the fundamental line bundle & $1$ & $4$ & $12$ & $36$ \\
Singular fibers & $6\,\mathrm{II}$ & $24\,\mathrm{II}$ & $72\,\mathrm{II}$ & $216\,\mathrm{II}$ \\
Mordell--Weil rank & $8$ & $16$ & $40$ & $76$ \\
\bottomrule
\end{tabular}
\caption{Invariants of the elliptic surfaces in the tower.}
\label{tab:tower_invariants}
\end{table}

The rank of $X_1$ was explained above, and the rank of $S_3=S$ is Theorem~\ref{thm:main}. The rank of $S_2$ can be read off from Section~\ref{sec_lower_bound}. Indeed, $S$ is the pullback of $S_2$ under $L_\beta$, and after the base change $u\colon A\to\PP^1$ this corresponds to the quotient of $\tC$ by the automorphisms $\tilde g$ with $g\in A[\beta]\subset A[2\beta]$. As in Section~\ref{sub:descent}, the sections of $S_2$ correspond to the classes in $\tW^{\flat}$ fixed by these automorphisms. By Lemma~\ref{lem:G}(d), the character $\lambda_Q$ is trivial on $A[\beta]$ if and only if $\lambda_Q^2=1$, that is, if and only if $Q\in A[2]$. By Proposition~\ref{prop:decomp} and the table in Remark~\ref{rem:seven}, we get
\[
    \rank\operatorname{MW}(S_2/\PP^1)=16+12+12+0=40 .
\]
The $36$ remaining independent sections of $S$ come from the two covers $Y_{Q_+}$ and $Y_{Q_-}$, and they do not descend to $S_2$. A similar analysis of the translations by $A[3]$ gives the rank $16$ of $S_1$; we omit the details.

\begin{remark}\normalfont
The tower above corresponds to the factorization $[12\beta]=[2\beta]\circ[6]$, whereas Section~\ref{sec_lower_bound} is based on the factorization $[12\beta]=[6]\circ[2\beta]$. The two are related as follows: the pullback of $X_1$ under $L_\beta$ is the elliptic surface $y^2=x^3+f_{18}(s)$ with $18$ singular fibers of Remark~\ref{rem:P1}, and its pullback under $L_{2\beta}$ is again $S$, since $L_\beta\circ L_{2\beta}=L_6$.
\end{remark}

\begin{remark}[Other choices of initial data]\normalfont
We have also experimented with other choices of the initial
rational elliptic surface and the Latt\`es map. In each case
the upper bound is computed by the method of
Section~\ref{sec_upper_bound}, and the lower bound comes from
pulling back sections.

For instance,
replacing $g(z)$ by
\[
    z^6+20z^3-8,
\]
whose roots are the
$u$-coordinates of the points of exact order four on $A$, and
keeping the same base change $L_6$, we obtain an elliptic surface
with $216$ singular fibers of type $\mathrm{II}$ whose
Mordell--Weil rank is at least $8$ and at most $20$.

Keeping $X_1$ fixed, we also considered the base changes under
$L_n$ for $1\le n\le 22$. The rank is $8$, $16$, $16$ or $76$
according as $\gcd(n,6)$ is $1$, $2$, $3$ or $6$. In other words,
it equals the rank of the pullback under $L_{\gcd(n,6)}$, and the
rest of the base change produces no new sections.

Finally, we varied the multiplicities of the roots of $f_{216}$.
The elliptic surfaces
\[
    y^2=x^3+f_{216}(t)^m,\qquad m=2,4,
\]
have singular fibers of type $\mathrm{IV}$ and $\mathrm{IV}^*$,
and Mordell--Weil rank at most $16$ and equal to $0$, respectively.
In all these experiments, we found no example of Mordell--Weil
rank greater than $76$.
\end{remark}

\begin{table}[p]
\centering
\caption{\sf \small The coefficients of the polynomial
$f_{216}(t)=\sum_{k=0}^{216}a_kt^k$ of Theorem~\ref{thm:main}.}\label{tab:coeff}
{\fontsize{8}{7.95}\selectfont
\begin{tabular}{@{}r@{\qquad}c@{}l@{}}
\toprule
$k$ & & $a_k$\\
\midrule
216 &  & 1\\
215 & $-$ & 216\\
214 & $-$ & 23328\\
213 &  & 335952\\
212 & $-$ & 33694488\\
211 &  & 559078848\\
210 &  & 28953385920\\
209 &  & 347776293312\\
208 & $-$ & 4938651837216\\
207 &  & 123638444625408\\
206 & $-$ & 258296093899776\\
205 &  & 18514137788199936\\
204 &  & 96618775299604992\\
203 & $-$ & 3446809418757390336\\
202 & $-$ & 20726016006789328896\\
201 & $-$ & 54278684954028453888\\
200 &  & 238500060263380482048\\
199 & $-$ & 18229352935351243603968\\
198 &  & 86317206286327297769472\\
197 & $-$ & 360974996071741202595840\\
196 & $-$ & 2173355485234213534728192\\
195 & $-$ & 20073220880293660763750400\\
194 & $-$ & 255267903471613484804997120\\
193 &  & 696012429364346680707907584\\
192 &  & 8943260254096179431036878848\\
191 & $-$ & 6923721844950661871066677248\\
190 &  & 102020694030655837289960177664\\
189 &  & 545174541225560378206670815232\\
188 &  & 4338355385876485636526784380928\\
187 & $-$ & 12746157898262007799523429056512\\
186 &  & 109695310790096812195709095772160\\
185 & $-$ & 1588182145652689147766444654592\\
184 & $-$ & 1264220327155521746003811807264768\\
183 &  & 6160072682983968158594986030399488\\
182 &  & 14978661982670910108675286065217536\\
181 &  & 123447332562515237654478959778201600\\
180 &  & 291897235890506445992760991662735360\\
179 & $-$ & 1106737229098398676487990312882405376\\
178 &  & 1465826512871647298860312574790991872\\
177 &  & 12075540295062957446697451941644992512\\
176 & $-$ & 98527581671769373116817585882546569216\\
175 & $-$ & 32695471035663987847384726546340118528\\
174 & $-$ & 140795708109548209687145295718322798592\\
173 & $-$ & 1295250304503333931961125713197704151040\\
172 & $-$ & 7699857885004858951107164031636656357376\\
171 & $-$ & 2267844062344363757111623198125003374592\\
170 & $-$ & 21676249523657633336886435669960063713280\\
169 & $-$ & 240454030874155386393819512139034272989184\\
168 &  & 465260931234053338745447979124543778193408\\
167 & $-$ & 118287577904613024996760284195573423144960\\
166 & $-$ & 5565882681358494707767684711431765699330048\\
165 &  & 2251625669832747539221889431929199672688640\\
164 & $-$ & 21423028982929926822841608404488894644486144\\
163 & $-$ & 59756112567793979111309809911765567862210560\\
162 & $-$ & 52344067451278567357488738152890047647449088\\
161 & $-$ & 600030086536877968701956201295870306256158720\\
160 & $-$ & 223709858899610526032046254173093704373370880\\
159 &  & 1314333438701493251925705205382609720152424448\\
158 & $-$ & 10026957609431593533085869769590975335415939072\\
157 &  & 9080102394421754785568059106998006910130585600\\
156 &  & 40442261087582877390482507682463390448291414016\\
155 & $-$ & 80231833329412626939881547785177944044821544960\\
154 &  & 147478840271887947724355214368295910946503655424\\
153 &  & 551988351381549810301637872270451039118374731776\\
152 &  & 97031393962244723607870005133886748528694263808\\
151 &  & 1039249774160836087779055672007325628094025302016\\
150 &  & 6452158467386335326207897139460143737897184395264\\
149 &  & 5372666335026592761723293339975865130017997455360\\
148 & $-$ & 4916297259298262028942425883787293151363061514240\\
147 &  & 66432822594236217771854298764613008846428663971840\\
146 &  & 53143040371029508796541913195883914454906972405760\\
145 & $-$ & 131571233114938670630814553622955395276404464549888\\
\bottomrule
\end{tabular}}
\end{table}

\begin{table}[p]
\centering
\addtocounter{table}{-1}%
\def\theHtable{\arabic{table}.2}%
\caption{\sf \small The coefficients of $f_{216}$ (continued).}
{\fontsize{8}{7.95}\selectfont
\begin{tabular}{@{}r@{\qquad}c@{}l@{}}
\toprule
$k$ & & $a_k$\\
\midrule
144 &  & 573452384298951942194029067357921914184422077235200\\
143 &  & 425144322968236070372335305567071315639255779246080\\
142 & $-$ & 683606444757299067449415842773014961949235826655232\\
141 &  & 4014651768348789374803617174552322823079415473242112\\
140 &  & 2619221946853651122983353922554969488130962207277056\\
139 &  & 905800161792689706830286217013850504413989079875584\\
138 &  & 24535901404051076512304397464030620609353892132552704\\
137 &  & 4523286438075586510301696841663773327642774539862016\\
136 &  & 30646612978397705566384894717651718188311884517605376\\
135 &  & 132588805422254187996900858570288051862276876487622656\\
134 & $-$ & 93766225757204430629298430873353323753525776698310656\\
133 &  & 199773295896443045072590217407310757297199897009717248\\
132 &  & 592908904234112486553023539762325097483271809647247360\\
131 & $-$ & 1044727044662853644512663127414688846789393932114460672\\
130 &  & 626566314010248691023095451126449097213764423871627264\\
129 &  & 1934385225315908275958851519537398108809380563039289344\\
128 & $-$ & 6108677509974360547083238490527395989236134054180421632\\
127 & $-$ & 511357663774872150865578719199461339496051204346085376\\
126 &  & 4224557280313675987595243985223428322932304593561845760\\
125 & $-$ & 25013238867767736324099121271069940517687734925038452736\\
124 & $-$ & 18353254913048193627794714258256338780968172012055822336\\
123 &  & 8871193507754811455566498438736836015854838601767452672\\
122 & $-$ & 78347233874856832557474083531293257805074298230810869760\\
121 & $-$ & 124477919830100923475592248345009261057144199397093933056\\
120 &  & 44617666680787299021176715437818642705254248674335129600\\
119 & $-$ & 200750386238561950630253352488990229530560253566239375360\\
118 & $-$ & 564106765620902373189452807907095735249401930631104954368\\
117 &  & 235344288973910646448691699159454816448191321667899752448\\
116 & $-$ & 489807338405812398268982280026357228046851419587446046720\\
115 & $-$ & 1965367883094796099919521642236148103345762824680646901760\\
114 &  & 793719067455108618561427965057485106594498688672044417024\\
113 & $-$ & 1432370673794265343031897693067546968533562509493079638016\\
112 & $-$ & 5478296110625623832819865450792771728851143063236039933952\\
111 &  & 1754080499239424535836931988687101007899802813165127860224\\
110 & $-$ & 4992258220435285992455502624159152667573355204256213237760\\
109 & $-$ & 12239667937792539637056640165089886245434313594447442477056\\
108 &  & 3092312884541733749449847931162594268465184117692089499648\\
107 & $-$ & 16695193900962187167782311642394874865105055040160036552704\\
106 & $-$ & 21087210297937126947189895903335178414822005990874662567936\\
105 &  & 7412578355625784895017410046345670882558098095148671959040\\
104 & $-$ & 46972925884287807890989581051954179434174920337566216486912\\
103 & $-$ & 24279818027547263840566255988240575569948381731406986870784\\
102 &  & 26104984634631352305321202263373453387349728772376842207232\\
101 & $-$ & 105956381014288932096511750890549396718413202948283518943232\\
100 & $-$ & 4861545362348854430910281413987335444595326463386593525760\\
99 &  & 84037393690155626740151289840882020005958343504004022009856\\
98 & $-$ & 186105894284495113635134220992743776741030072402770311249920\\
97 &  & 55452919626541781629963703662236272711507172477218265759744\\
96 &  & 215375084677091011061176271136087798253244333643782921650176\\
95 & $-$ & 243170140795232508804027525681825553178431935950501519032320\\
94 &  & 150359984361176431306009436032135468155145798658891314102272\\
93 &  & 451294370431630095295758655694266206825622743098150728237056\\
92 & $-$ & 206303810764996653625725071669168595586384196750530314240000\\
91 &  & 217867435381895116253387857577879578359758230161631551160320\\
90 &  & 807500957313658047543890580738447978816291277228475726954496\\
89 & $-$ & 29180743742055839851859308880709884115146952142937735036928\\
88 &  & 152976849428995448351823007713770047775967400400255144951808\\
87 &  & 1271610432111914842489981748222243212482370443065827767877632\\
86 &  & 262562695498949060418802719727480941626593108563447320150016\\
85 & $-$ & 94425988387650301334891218743340455152410609629138480267264\\
84 &  & 1785751079086000611993237297669812526360696071714322687983616\\
83 &  & 578907116436265971733081184119494573315458598617083243659264\\
82 & $-$ & 407229625417404304673041231638596252954450512787192225464320\\
81 &  & 2241105757065143371641031664628916816740735754820052076986368\\
80 &  & 806955337273192410826711511403556886438291252755054347681792\\
79 & $-$ & 541659551492096131828622872912809193732924091293222349832192\\
78 &  & 2512803415880290780519885040306538362572842175002223281438720\\
77 &  & 836196674479497338970466588636684145750960480458230246408192\\
76 & $-$ & 348125412466698970283861805900764520382047150233986019622912\\
75 &  & 2521307742276316195203524943124831365722031239363819722506240\\
74 &  & 591633379021335360033852924806157074308686648315062444359680\\
73 &  & 60964951586550094843007521437902824461477715264535997186048\\
72 &  & 2265272911395319746422186423028480735643860187902423701913600\\
\bottomrule
\end{tabular}}
\end{table}

\begin{table}[p]
\centering
\addtocounter{table}{-1}%
\def\theHtable{\arabic{table}.3}%
\caption{\sf \small The coefficients of $f_{216}$ (continued).}
{\fontsize{8}{7.95}\selectfont
\begin{tabular}{@{}r@{\qquad}c@{}l@{}}
\toprule
$k$ & & $a_k$\\
\midrule
71 &  & 113448157279042783463936940497685048677755306319397016043520\\
70 &  & 405839899104732591973709782130297886652626339901207033675776\\
69 &  & 1807549973620269856155567038701652939949375395964622209024000\\
68 & $-$ & 403316609945796766084959209173511226362824639299138606858240\\
67 &  & 488479188791333177716291389069384520235125501219056868392960\\
66 &  & 1252535268704135810589528103004201110496302633270958434025472\\
65 & $-$ & 721514091445898195018540369849330657154423746068911979757568\\
64 &  & 327741635412697651195800987894122611075182807483570456625152\\
63 &  & 729115976381396462501592725832493828720843491941173816197120\\
62 & $-$ & 742375731710668637888281512809190724017836245639804615655424\\
61 &  & 85664289822109937943210527014654050287186717375932749840384\\
60 &  & 347359777394811631111341116337074088866456592088807199735808\\
59 & $-$ & 554699479755189542396582788550150163665401993367165576675328\\
58 & $-$ & 89103289550196380835440115221089499311199516531745166983168\\
57 &  & 140244643863442823701760987327526896113431469149052987244544\\
56 & $-$ & 320835351492756968802019212804855365573224820976229080367104\\
55 & $-$ & 148285245357953393958421817447699492082423302182656710541312\\
54 &  & 58572816018275779133028708621643132220961229721953644838912\\
53 & $-$ & 148468745685016076409582219679746692953492464973088701808640\\
52 & $-$ & 125886353515705363229234329150616597869388618301668220469248\\
51 &  & 30866764944539203856471741791896877364122918673435873771520\\
50 & $-$ & 57701014852399906394840636557221549117875939498946031779840\\
49 & $-$ & 76875239999500374306673490928723764196757233371033200754688\\
48 &  & 16535762353225858197607793953893383991372350919635292389376\\
47 & $-$ & 21140024364988603918607892809288723219001360753441342750720\\
46 & $-$ & 36258762180138778953773019152942208319577719396915187023872\\
45 &  & 6838984732537926605800396050778826417204639871769446973440\\
44 & $-$ & 8569697637878181369181330556784274937475490534024890286080\\
43 & $-$ & 13341124579581250048553551929668690003094059389181510025216\\
42 &  & 2052077870565965741200570671546232643351315612806366101504\\
41 & $-$ & 3835050728762558481287541984720956169734629532651105550336\\
40 & $-$ & 3711963242221297980911938090902834760723436747471437430784\\
39 &  & 566704094732248449226438755592819103377039668354861760512\\
38 & $-$ & 1586130568362591243603671204254770296816708612513360510976\\
37 & $-$ & 699582292301272719394210814621344631211219927591441924096\\
36 &  & 225245077413289375326730523692682006573656108929342504960\\
35 & $-$ & 520199876410363553113528293870063244260935874814742102016\\
34 & $-$ & 50619645303211430968903349835944780119504161889434206208\\
33 &  & 100543603697763661623018158039466101602897732456276819968\\
32 & $-$ & 121149322493306157268963887910279815780414583715515072512\\
31 &  & 16352923136859642741615381161145937639520735819326291968\\
30 &  & 34690843769321361457494003896199991469693709264793632768\\
29 & $-$ & 17179007169700743695662780184316033422710170952113586176\\
28 &  & 5926565589730360465286248686582376834562106069576843264\\
27 &  & 8826266401361331763233402481224229650772052160907575296\\
26 & $-$ & 793517654888799035939469665074645334507022904713019392\\
25 &  & 591590939747059575759345344744319362971735367092273152\\
24 &  & 1738661134404066398608197260735877157288674538291200000\\
23 &  & 186322461166039094725700743603532956503215890508021760\\
22 & $-$ & 77109031118495301112837115263393073097544216155783168\\
21 &  & 269068323461900500693336307278846641812902374612664320\\
20 &  & 46354672129473980178592091960968531421871615497994240\\
19 & $-$ & 18873122484275715272316019269762437508380281691701248\\
18 &  & 31330167262123884166507867961646787401519573667676160\\
17 &  & 5585197371913665064860223082154893321884908839239680\\
16 & $-$ & 146084039508209392243176707945684801438097403281408\\
15 &  & 2688744251908891939406235733878953950310536442806272\\
14 &  & 64122697544631079538402110052603239519895785832448\\
13 &  & 178514945678479348014619417822880922600653702823936\\
12 &  & 174371755562258792361338481692930210415954200887296\\
11 & $-$ & 50883063951229958821775080757604086563338618667008\\
10 &  & 7410254688767019712651210947575466302350685110272\\
9 &  & 2038373132736768353137091755045974713524851572736\\
8 & $-$ & 3116893619298993068901586102998127117119126503424\\
7 & $-$ & 569003513740508849456283851726622943825090314240\\
6 &  & 120524377425458752768429789404528069759071158272\\
5 & $-$ & 21375264272791602281161985964333454503482228736\\
4 & $-$ & 32514486499457648540359077241521311075719446528\\
3 &  & 401413413573551216547642928907670507107647488\\
2 & $-$ & 1204240240720653649642928786723011521322942464\\
1 &  & 0\\
0 &  & 22300745198530623141535718272648361505980416\\
\bottomrule
\end{tabular}}
\end{table}

\clearpage

\bibliographystyle{alpha}
\bibliography{bibfile}

@book{Ser77,
    AUTHOR = {Serre, Jean-Pierre},
     TITLE = {Linear representations of finite groups},
    SERIES = {Graduate Texts in Mathematics},
    VOLUME = {42},
 PUBLISHER = {Springer-Verlag, New York-Heidelberg},
      YEAR = {1977},
}

@article{Mum66,
  author  = {Mumford, David},
  title   = {On the equations defining abelian varieties. {I}},
  journal = {Invent. Math.},
  volume  = {1},
  number  = {4},
  pages   = {287--354},
  year    = {1966},
  doi     = {10.1007/BF01389737}
}

@book{BLR90,
    AUTHOR = {Bosch, Siegfried and L{\"u}tkebohmert, Werner and Raynaud, Michel},
     TITLE = {N{\'e}ron models},
    SERIES = {Ergebnisse der Mathematik und ihrer Grenzgebiete (3)},
    VOLUME = {21},
 PUBLISHER = {Springer-Verlag, Berlin},
      YEAR = {1990},
}

@book{MFK94,
    AUTHOR = {Mumford, D. and Fogarty, J. and Kirwan, F.},
     TITLE = {Geometric invariant theory},
    SERIES = {Ergebnisse der Mathematik und ihrer Grenzgebiete (2)},
    VOLUME = {34},
   EDITION = {Third},
 PUBLISHER = {Springer-Verlag, Berlin},
      YEAR = {1994},
}

@incollection{Ser58,
    AUTHOR = {Serre, Jean-Pierre},
     TITLE = {Sur la topologie des vari\'{e}t\'{e}s alg\'{e}briques en caract\'{e}ristique {$p$}},
 BOOKTITLE = {Symposium internacional de topolog\'{\i}a algebraica},
     PAGES = {24--53},
 PUBLISHER = {Universidad Nacional Aut\'{o}noma de M\'{e}xico and UNESCO, Mexico City},
      YEAR = {1958},
}

@article{BCP97,
    AUTHOR = {Bosma, Wieb and Cannon, John and Playoust, Catherine},
     TITLE = {The {M}agma algebra system. {I}. {T}he user language},
   JOURNAL = {J. Symbolic Comput.},
    VOLUME = {24},
      YEAR = {1997},
     PAGES = {235--265},
}

@misc{Conrad,
  author = {Keith Conrad},
  title = {Cyclotomic Extensions},
  howpublished = {\url{https://kconrad.math.uconn.edu/blurbs/galoistheory/cyclotomic.pdf}}
}

@book{Sti09,
  author    = {Stichtenoth, Henning},
  title     = {Algebraic Function Fields and Codes},
  series    = {Graduate Texts in Mathematics},
  volume    = {254},
  edition   = {2nd},
  publisher = {Springer-Verlag},
  address   = {Berlin},
  year      = {2009},
  doi       = {10.1007/978-3-540-76878-4}
}

@book{Sil09,
    AUTHOR = {Silverman, Joseph H.},
     TITLE = {The arithmetic of elliptic curves},
    SERIES = {Graduate Texts in Mathematics},
    VOLUME = {106},
   EDITION = {Second},
 PUBLISHER = {Springer, Dordrecht},
      YEAR = {2009},
}

@book{Mum70,
    AUTHOR = {Mumford, David},
     TITLE = {Abelian varieties},
    SERIES = {Tata Institute of Fundamental Research Studies in Mathematics},
    VOLUME = {5},
 PUBLISHER = {Oxford University Press, London},
      YEAR = {1970},
}

@book {BirLan04-complexAV,
    AUTHOR = {Birkenhake, Christina and Lange, Herbert},
     TITLE = {Complex abelian varieties},
    SERIES = {Grundlehren der mathematischen Wissenschaften [Fundamental
              Principles of Mathematical Sciences]},
    VOLUME = {302},
   EDITION = {Second},
 PUBLISHER = {Springer-Verlag, Berlin},
      YEAR = {2004},
     PAGES = {xii+635},
      ISBN = {3-540-20488-1},
   MRCLASS = {14-02 (14H37 14Kxx 32G20)},
  MRNUMBER = {2062673},
MRREVIEWER = {Fumio\ Hazama},
       DOI = {10.1007/978-3-662-06307-1},
       URL = {https://doi.org/10.1007/978-3-662-06307-1},
}

@article{ButlerElsenhans26,
  author  = {Butler, Blair and Elsenhans, Andreas-Stephan},
  title   = {Arithmetic information of rational elliptic surfaces,
             and {Shioda}'s rank 68 surface},
  journal = {Research in Number Theory},
  volume  = {12},
  number  = {4},
  pages   = {108},
  year    = {2026},
  doi     = {10.1007/s40993-026-00803-5},
  url     = {https://doi.org/10.1007/s40993-026-00803-5}
}

@article{Elkies-survey,
    title={Three lectures on elliptic surfaces and curves of high rank},
    author={Elkies, Noam D},
  journal={arXiv:0709.2908},
  year={2007}
}

@article {FL25,
    AUTHOR = {Farb, Benson and Looijenga, Eduard},
     TITLE = {The smooth {M}ordell-{W}eil group and mapping class groups of
              elliptic surfaces},
   JOURNAL = {Algebr. Geom.},
  FJOURNAL = {Algebraic Geometry},
    VOLUME = {12},
      YEAR = {2025},
    NUMBER = {6},
     PAGES = {837--868},
      ISSN = {2313-1691,2214-2584},
   MRCLASS = {57K40 (11G05 14D05 57S05)},
  MRNUMBER = {4982215},
MRREVIEWER = {Allan\ Edmonds},
       DOI = {10.14231/ag-2025-025},
       URL = {https://doi.org/10.14231/ag-2025-025},
}

@article {Heijne12,
    AUTHOR = {Heijne, Bas},
     TITLE = {The maximal rank of elliptic {D}elsarte surfaces},
   JOURNAL = {Math. Comp.},
  FJOURNAL = {Mathematics of Computation},
    VOLUME = {81},
      YEAR = {2012},
    NUMBER = {278},
     PAGES = {1111--1130},
      ISSN = {0025-5718,1088-6842},
   MRCLASS = {11G05 (11G35 14J27)},
  MRNUMBER = {2869052},
MRREVIEWER = {Remke\ Kloosterman},
       DOI = {10.1090/S0025-5718-2011-02529-9},
       URL = {https://doi.org/10.1090/S0025-5718-2011-02529-9},
}

@article {Kodaira63,
    AUTHOR = {Kodaira, K.},
     TITLE = {On compact analytic surfaces. {II}, {III}},
   JOURNAL = {Ann. of Math. (2)},
  FJOURNAL = {Annals of Mathematics. Second Series},
    VOLUME = {77},
      YEAR = {1963},
     PAGES = {563--626; 78 (1963), 1--40},
      ISSN = {0003-486X},
   MRCLASS = {32.44 (14.20)},
  MRNUMBER = {184257},
MRREVIEWER = {M.\ F.\ Atiyah},
       DOI = {10.2307/1970500},
       URL = {https://doi.org/10.2307/1970500},
}

@article{Lattes1918,
  author  = {Latt{\`e}s, Samuel},
  title   = {Sur l'it{\'e}ration des substitutions rationnelles et les fonctions de {P}oincar{\'e}},
  journal = {Comptes Rendus Hebdomadaires des S{\'e}ances de l'Acad{\'e}mie des Sciences},
  volume  = {166},
  year    = {1918},
  pages   = {26--28}
}

@article {Lib12,
    AUTHOR = {Libgober, A.},
     TITLE = {Factors of {J}acobians and isotrivial elliptic surfaces},
   JOURNAL = {J. Singul.},
  FJOURNAL = {Journal of Singularities},
    VOLUME = {5},
      YEAR = {2012},
     PAGES = {115--123},
   MRCLASS = {14J27 (14H40)},
  MRNUMBER = {2928938},
MRREVIEWER = {Alice Garbagnati},
       DOI = {10.5427/jsing.2012.5i},
       URL = {https://doi.org/10.5427/jsing.2012.5i},
}

@incollection{Milnor06,
    AUTHOR = {Milnor, John},
     TITLE = {On {L}att\`es maps},
 BOOKTITLE = {Dynamics on the {R}iemann sphere},
     PAGES = {9--43},
 PUBLISHER = {Eur. Math. Soc., Z\"urich},
      YEAR = {2006},
  MRNUMBER = {2348953},
       DOI = {10.4171/011-1/1},
       URL = {https://doi.org/10.4171/011-1/1},
}

@book {Miranda,
    AUTHOR = {Miranda, Rick},
     TITLE = {The basic theory of elliptic surfaces},
    SERIES = {Dottorato di Ricerca in Matematica. [Doctorate in Mathematical
              Research]},
 PUBLISHER = {ETS Editrice, Pisa},
      YEAR = {1989},
     PAGES = {vi+108},
   MRCLASS = {14J27},
  MRNUMBER = {1078016},
MRREVIEWER = {Ulf Persson},
}

@article {Ulmer,
    AUTHOR = {Ulmer, Douglas},
     TITLE = {Elliptic curves with large rank over function fields},
   JOURNAL = {Ann. of Math. (2)},
  FJOURNAL = {Annals of Mathematics. Second Series},
    VOLUME = {155},
      YEAR = {2002},
    NUMBER = {1},
     PAGES = {295--315},
      ISSN = {0003-486X},
   MRCLASS = {11G40 (11G05)},
  MRNUMBER = {1888802},
MRREVIEWER = {Chandan Singh Dalawat},
       DOI = {10.2307/3062158},
       URL = {https://doi.org/10.2307/3062158},
}

@article {RS01,
    AUTHOR = {Rubin, Karl and Silverberg, Alice},
     TITLE = {Rank frequencies for quadratic twists of elliptic curves},
   JOURNAL = {Experiment. Math.},
  FJOURNAL = {Experimental Mathematics},
    VOLUME = {10},
      YEAR = {2001},
    NUMBER = {4},
     PAGES = {559--569},
      ISSN = {1058-6458,1944-950X},
   MRCLASS = {11G05 (14G25)},
  MRNUMBER = {1881757},
MRREVIEWER = {Ivica\ Gusi\'c},
       URL = {http://projecteuclid.org/euclid.em/1069855256},
}

@article{TS67,
  author   = {Tate, John and Shafarevich, Igor R.},
  title    = {The rank of elliptic curves},
  journal  = {Dokl. Akad. Nauk SSSR},
  volume   = {175},
  year     = {1967},
  pages    = {770--773},
  mrnumber = {237508}
}

@incollection {SchShi,
    AUTHOR = {Sch\"{u}tt, Matthias and Shioda, Tetsuji},
     TITLE = {Elliptic surfaces},
 BOOKTITLE = {Algebraic geometry in {E}ast {A}sia---{S}eoul 2008},
    SERIES = {Adv. Stud. Pure Math.},
    VOLUME = {60},
     PAGES = {51--160},
 PUBLISHER = {Math. Soc. Japan, Tokyo},
      YEAR = {2010},
   MRCLASS = {14J27 (11G05 14J20 14J28)},
  MRNUMBER = {2732092},
MRREVIEWER = {I. Dolgachev},
       DOI = {10.2969/aspm/06010051},
       URL = {https://doi.org/10.2969/aspm/06010051},
}

@article{Shioda1992,
  author  = {Shioda, Tetsuji},
  title   = {Some remarks on elliptic curves over function fields},
  journal = {Ast{\'e}risque},
  number  = {209},
  year    = {1992},
  pages   = {99--114},
  note    = {Journ{\'e}es arithm{\'e}tiques de Gen{\`e}ve (9--13 septembre 1991)}
}

@article {Shi86,
    AUTHOR = {Shioda, Tetsuji},
     TITLE = {An explicit algorithm for computing the {P}icard number of
              certain algebraic surfaces},
   JOURNAL = {Amer. J. Math.},
  FJOURNAL = {American Journal of Mathematics},
    VOLUME = {108},
      YEAR = {1986},
    NUMBER = {2},
     PAGES = {415--432},
      ISSN = {0002-9327},
   MRCLASS = {14J05 (14C22)},
  MRNUMBER = {833362},
MRREVIEWER = {L. B\u{a}descu},
       DOI = {10.2307/2374678},
       URL = {https://doi.org/10.2307/2374678},
}

@book {SchShi19,
    AUTHOR = {Sch\"{u}tt, Matthias and Shioda, Tetsuji},
     TITLE = {Mordell--{W}eil lattices},
    SERIES = {Ergebnisse der Mathematik und ihrer Grenzgebiete. 3. Folge. A
              Series of Modern Surveys in Mathematics [Results in
              Mathematics and Related Areas. 3rd Series. A Series of Modern
              Surveys in Mathematics]},
    VOLUME = {70},
 PUBLISHER = {Springer, Singapore},
      YEAR = {2019},
     PAGES = {xvi+431},
      ISBN = {978-981-32-9300-7; 978-981-32-9301-4},
   MRCLASS = {11G05 (11F80 11H06 14J20 14J26 14J27 14J28)},
  MRNUMBER = {3970314},
MRREVIEWER = {\'{A}lvaro Lozano-Robledo},
       DOI = {10.1007/978-981-32-9301-4},
       URL = {https://doi.org/10.1007/978-981-32-9301-4},
}

@article {Schoen88,
    AUTHOR = {Schoen, Chad},
     TITLE = {Hodge classes on self-products of a variety with an
              automorphism},
   JOURNAL = {Compositio Math.},
  FJOURNAL = {Compositio Mathematica},
    VOLUME = {65},
      YEAR = {1988},
    NUMBER = {1},
     PAGES = {3--32},
      ISSN = {0010-437X},
   MRCLASS = {14C30 (14K99)},
  MRNUMBER = {930145},
MRREVIEWER = {Gerd Faltings},
       URL = {http://www.numdam.org/item?id=CM_1988__65_1_3_0},
}

@book {Sil86,
    AUTHOR = {Silverman, Joseph H.},
     TITLE = {The arithmetic of elliptic curves},
    SERIES = {Graduate Texts in Mathematics},
    VOLUME = {106},
 PUBLISHER = {Springer-Verlag, New York},
      YEAR = {1986},
     PAGES = {xii+400},
      ISBN = {0-387-96203-4},
   MRCLASS = {11G05 (14Gxx 14K07 14K15)},
  MRNUMBER = {817210},
MRREVIEWER = {Robert\ S.\ Rumely},
       DOI = {10.1007/978-1-4757-1920-8},
       URL = {https://doi.org/10.1007/978-1-4757-1920-8},
}

@article {PPVW19,
    AUTHOR = {Park, Jennifer and Poonen, Bjorn and Voight, John and Wood,
              Melanie Matchett},
     TITLE = {A heuristic for boundedness of ranks of elliptic curves},
   JOURNAL = {J. Eur. Math. Soc. (JEMS)},
  FJOURNAL = {Journal of the European Mathematical Society (JEMS)},
    VOLUME = {21},
      YEAR = {2019},
    NUMBER = {9},
     PAGES = {2859--2903},
      ISSN = {1435-9855},
   MRCLASS = {11G05 (11G40 11P21 14H52)},
  MRNUMBER = {3985613},
MRREVIEWER = {John L. Boxall},
       DOI = {10.4171/JEMS/893},
       URL = {https://doi.org/10.4171/JEMS/893},
}

@article{MPD26,
  author  = {Mula, Marzio and Pintore, Federico and Taufer, Daniele},
  title   = {The {Hessian} of elliptic curves as a {Latt{\`e}s} map},
  journal = {Mathematics of Computation},
  year    = {2026},
  doi     = {10.1090/mcom/4277},
  eprint  = {2407.17042},
  archivePrefix = {arXiv},
  primaryClass  = {math.NT}
}

\end{document}